\documentclass[11pt,a4paper,reqno]{amsart}

\usepackage[dvipsnames]{xcolor}
\usepackage[color,all]{xy}
\usepackage{amsmath,amsfonts,amssymb,amsthm,mathrsfs}
\usepackage{tikz}
\usetikzlibrary{matrix,positioning,decorations.markings,arrows,decorations.pathmorphing,backgrounds,fit,positioning,shapes.symbols,chains,shadings,fadings,calc}
\usepackage{tikz-cd}
\usepackage[colorlinks,linkcolor=blue!72,anchorcolor=orange,citecolor=red,urlcolor=Emerald,bookmarksopen,bookmarksdepth=2]{hyperref}
\usepackage{bookmark}

\usepackage[shortlabels]{enumitem}
\usepackage{comment}

\theoremstyle{plain}
\newtheorem{theorem}{Theorem}[section]

\newtheorem{lemma}[theorem]{Lemma}
\newtheorem{corollary}[theorem]{Corollary}
\newtheorem{proposition}[theorem]{Proposition}
\numberwithin{equation}{section}
\theoremstyle{definition}
\newtheorem{definition}[theorem]{Definition}
\newtheorem{example}[theorem]{Example}
\newtheorem{remark}[theorem]{Remark}

\DeclareMathOperator{\add}{add}
\DeclareMathOperator{\coh}{coh}
\DeclareMathOperator{\ind}{ind}
\DeclareMathOperator{\thick}{thick}
\DeclareMathOperator{\per}{per}

\DeclareMathOperator{\End}{End}
\DeclareMathOperator{\Hom}{Hom}
\DeclareMathOperator{\Ext}{Ext}

\DeclareMathOperator{\pd}{pd}
\DeclareMathOperator{\id}{id}
\DeclareMathOperator{\gl}{gl.dim}
\DeclareMathOperator{\REnd}{\mathbf{R}End}
\DeclareMathOperator{\RHom}{\mathbf{R}Hom}
\newcommand{\Lotimes}{\overset{\mathrm L}{\otimes}}
\DeclareMathOperator{\huaEnd}{\mathcal{E}\!nd}
\DeclareMathOperator{\huaHom}{\mathcal{H}\!om}

\newcommand{\Dfd}{\D_{\mathrm{fd}}}

\newcommand{\T}{\mathcal{T}}
\newcommand{\F}{\mathcal{F}}
\newcommand{\Hh}{\mathcal{H}}
\newcommand{\tstr}{\mathfrak{t}}
\newcommand{\C}{\huaC}

\newcommand{\X}{\mathcal X}
\newcommand{\Y}{\mathcal Y}
\newcommand{\V}{\mathcal V}
\newcommand{\U}{\mathcal U}
\newcommand{\qis}{\simeq_{\mathrm{qi}}}
\newcommand{\Coh}{\mathrm{coh}}
\newcommand{\D}{\mathrm D}
\newcommand{\sgldim}{\operatorname{s.gl.dim}}

\newcommand{\Ddg}{\mathrm D_{\mathrm{dg}}}
\renewcommand{\mod}{\operatorname{mod}}
\newcommand{\emod}[2]{#1\text{-}\!\mod #2}
\newcommand{\PP}{\mathbf{P}}
\newcommand{\QQ}{\mathbf{Q}}
\newcommand{\real}{\mathcal{R}}
\renewcommand{\k}{\mathbf{k}}
\newcommand{\extend}[2]{#1\text{-}#2}
\newcommand{\eheart}[2]{#2^{[-#1+1,0]}}
\newcommand{\eend}[2]{#1\text{-}\huaEnd_{#2}}
\newcommand{\huaD}{\mathcal{D}}
\newcommand{\huaC}{\mathcal{C}}

\begin{document}

\title{Quasi-$d$-tilted differential graded algebras}

\author{Chenhui Liu}
\address{LC: School of Mathematical Sciences,
Beijing Normal University,
100875 Beijing,
China}
\email{202631130047@mail.bnu.edu.cn}

\author{Jifen Liu}
\address{LJ: School of Mathematical Sciences, Laboratory of Mathematics and Complex Systems, \newline 
\indent MOE, Beijing Normal University,
100875 Beijing,
China}
\email{liujifen24@163.com}

\author{Yu Zhou}
\address{ZY: School of Mathematical Sciences,
Beijing Normal University,
100875 Beijing,
China}
\email{yuzhoumath@gmail.com}


\thanks{The work was supported by the National Natural Science Foundation of China (Grant No. 12671045).}

\begin{abstract}
	For each positive integer $d$, we introduce quasi-$d$-tilted and $d$-tilted dg algebras. We give higher analogues of two classical characterizations of quasi-tilted algebras, one in terms of shod $s$-torsion pairs in $d$-extended module categories and the other in terms of strong global dimension. In the first characterization, the torsion pair can be chosen to be functorially finite precisely in the $d$-tilted case. We also define piecewise hereditary proper connective dg algebras and show that a proper connective dg algebra is piecewise hereditary if and only if it is quasi-$d$-tilted for some $d\geq 1$.
\end{abstract}
    
\maketitle

%===============================================================%
\section{Introduction}
%===============================================================%

Tilting theory relates the module categories of two finite-dimensional algebras through a tilting module, the torsion pairs it induces, and the associated derived functors (cf.~\cite{BGP,APR,BB}). A classical example is provided by a tilting module over a finite-dimensional hereditary algebra. Its endomorphism algebra is called a tilted algebra, and the indecomposable modules and the Auslander–Reiten quiver of this algebra can be described in terms of the module category of the hereditary algebra \cite{HaRi}.

Happel, Reiten and Smal{\o} \cite{HappelReitenSmalo} extended this construction by considering tilting objects in an Ext-finite hereditary abelian category. They characterized the resulting endomorphism algebras, called \emph{quasi-tilted algebras}, by homological conditions: A finite-dimensional algebra is quasi-tilted if and only if its global dimension is at most two and every indecomposable module has either projective dimension at most one or injective dimension at most one. A finite-dimensional algebra satisfying this condition on indecomposable modules is called \emph{shod} (short for small homological dimension). Coelho and Lanzilotta \cite{CoelhoLanzilotta} showed that this condition is equivalent to the existence of a split torsion pair whose torsion modules have injective dimension at most one and whose torsion-free modules have projective dimension at most one. Happel and Zacharia \cite{HZ08} gave another characterization of quasi-tilted algebras, showing that a finite-dimensional algebra is quasi-tilted if and only if its strong global dimension is at most two.

Passing from tilting objects to 2-term silting objects enlarges the class of algebras obtained in this way. Buan and Zhou \cite{BuanZhouSilted} showed that every shod algebra over an algebraically closed field is the endomorphism algebra of a 2-term silting object in the bounded derived category of an Ext-finite hereditary abelian category. Endomorphism algebras of silting complexes of arbitrary length have also been studied. Over a finite-dimensional hereditary algebra, Angeleri H\"{u}gel, Lanzilotta, Liu and Trepode \cite{ALLT} showed that the module category of the endomorphism algebra of an $n$-term silting complex admits a separated $n$-section. Over Ext-finite hereditary abelian categories, Dai, Fu and Peng \cite{DaiFuPeng} showed that the class of such endomorphism algebras is closed under idempotent quotients, idempotent subalgebras and $\tau$-tilting reduction. 

To study the torsion theory induced by silting complexes of arbitrary length, Gupta \cite{Gu24} and Zhou \cite{Zhou} considered extended module categories, which are full subcategories of the bounded derived category of modules over a finite-dimensional algebra consisting of complexes whose cohomology is concentrated in a fixed interval of degrees. For related work, see also \cite{MochizukiPlogmann,WeiZhou,HuangZhang}. Building on these developments, Liu and Zhou \cite{LZ26} extended the Brenner-Butler theorem to extended module categories. Let $\PP$ be a $(d+1)$-term silting object over a proper $d$-truncated non-positive dg algebra $A$, and let $B$ be the $d$-truncated dg endomorphism algebra of $\PP$. Their theorem relates the $s$-torsion pair induced by $\PP$ in the $d$-extended module category $\emod{d}{A}$ of $A$ to an $s$-torsion pair in $\emod{d}{B}$. The resulting equivalences identify the torsion class on each side with the torsion-free class on the other. When $A$ is a finite-dimensional hereditary algebra, the induced $s$-torsion pair in $\emod{d}{B}$ is split. In this case, they also describe all almost split triangles in $\emod{d}{B}$ in terms of the almost split triangles in the two corresponding classes in $\emod{d}{A}$ and an explicit family of connecting triangles.
	
In this paper we introduce quasi-$d$-tilted dg algebras by considering dg endomorphism algebras of tilting objects in $d$-extended hereditary categories. We give higher analogues of the two classical characterizations of quasi-tilted algebras recalled above. The first approach, based on $s$-torsion pairs and homological dimensions in $d$-extended module categories, also yields a characterization of $d$-tilted dg algebras. The second, based on strong global dimension, also yields a characterization of piecewise hereditary dg algebras.

Fix a field $\k$ and an integer $d\ge1$. For an Ext-finite hereditary $\k$-linear abelian category $\Hh$, the $d$-extended heart of the canonical $t$-structure on the bounded derived category $\D^b(\Hh)$ of $\Hh$ is
\[
\extend{d}{\Hh}:=\{X\in\D^b(\Hh)\mid H^i(X)=0\ \text{for all}\ i\notin[-d+1,0]\}.
\]

\begin{definition}\label{def:tilt}
    An object $T\in\extend{d}{\Hh}$ is called \emph{tilting} if the following conditions hold.
    \begin{enumerate}[(i)]
    \item $\Hom_{\D^b(\Hh)}(T,T[i])=0$ for every $i>0$.
    \item For every $X\in\extend{d}{\Hh}$, if $\Hom_{\D^b(\Hh)}(T,X[i])=0$ for all $i\in\mathbb Z$, then $X=0$.
    \end{enumerate}
\end{definition}

When $d=1$, this coincides with the usual notion of tilting objects in $\Hh$; see \cite[Section~I.4]{HappelReitenSmalo} and \cite[Remark~4.9]{BuanZhouSilted}.

A differential graded (or dg for short) $\k$-algebra is called proper and connective if its total cohomology is finite-dimensional and concentrated in non-positive degrees.

\begin{definition}
	A proper connective dg $\k$-algebra $B$ is called \emph{quasi-$d$-tilted} if $B$ is quasi-isomorphic to $\REnd_{\Hh}(T)$ for an Ext-finite hereditary $\k$-linear abelian category $\Hh$ and a tilting object $T\in\extend{d}{\Hh}$. Here $\REnd_{\Hh}(T)$ denotes the dg endomorphism algebra of a representative of $T$ in the standard dg enhancement of $\D^b(\Hh)$; see \eqref{eq:RHom} for more details.

    We call $B$ \emph{$d$-tilted} if $\Hh$ can be chosen to be $\mod H$ for some finite-dimensional hereditary algebra $H$.
\end{definition}

For finite-dimensional algebras, the case $d=1$ recovers the classical notions of quasi-tilted algebras \cite{HappelReitenSmalo} and tilted algebras \cite{HaRi}, respectively.

For a proper connective dg $\k$-algebra $B$, let $\Dfd(B)$ be its finite-dimensional derived category. We define the $d$-extended module category of $B$ as
\[\emod{d}{B}:=\{X\in\Dfd(B)\mid H^i(X)=0\ \text{for all}\ i\notin[-d+1,0]\}.\]

A proper connective dg $\k$-algebra is called $d$-truncated if its total cohomology is concentrated in $[-d+1,0]$. The dimensions $\gl$, $\pd$ and $\id$ in the following theorem are taken in the sense of Definition~\ref{def:homological-dims}, with $\Dfd(B)$ as the ambient triangulated category.
	
\begin{theorem}[Theorem~\ref{main thm}]
    Let $B$ be a proper connective dg $\k$-algebra. Then $B$ is quasi-$d$-tilted if and only if $B$ is $d$-truncated, $\gl(\emod{d}{B})\leq2d$ and $\emod{d}{B}$ admits a split $s$-torsion pair $(\T,\F)$ such that 
    \[\id_{\emod{d}{B}}\T\leq d\quad\text{and}\quad\pd_{\emod{d}{B}}\F\leq d.\]
    In this case, $B$ is $d$-tilted if and only if such a pair can be chosen to be functorially finite.
\end{theorem}

We now let $d$ vary. To characterize the dg algebras that are quasi-$d$-tilted for some $d\geq1$, we introduce the following dg analogue of the notion of a piecewise hereditary algebra \cite{Piecehereditary}.

\begin{definition}\label{def:piecewise-hereditary-dg}
A proper connective dg $\k$-algebra $B$ is called \emph{piecewise hereditary} if there exists a triangle equivalence $\Dfd(B)\simeq \D^b(\Hh)$ for an Ext-finite hereditary $\k$-linear abelian category $\Hh$.
\end{definition}

For a proper connective dg $\k$-algebra $B$, we denote by $\sgldim B$ its strong global dimension (see Definition~\ref{def:sgldim}). For finite-dimensional algebras, this agrees with the usual notion of strong global dimension; cf. \cite{HZ08}.

\begin{theorem}[Theorems~\ref{thm:sgldim-hereditary}
and~\ref{thm:quasi-sgldim}]
    Let $B$ be a proper connective dg $\k$-algebra. Then the following are equivalent.
    \begin{enumerate}
        \item $B$ is piecewise hereditary.
        \item $\sgldim B<\infty$.
        \item $B$ is quasi-$d$-tilted for some $d\geq 1$.
        \item $B$ is quasi-isomorphic to the dg endomorphism algebra of a silting object in $\D^b(\Hh)$ for some Ext-finite hereditary $\k$-linear abelian category $\Hh$.
    \end{enumerate}
    Moreover, for a fixed $d\geq 1$, $B$ is quasi-$d$-tilted if and only if $B$ is $d$-truncated and $\sgldim B\leq d+1$.
\end{theorem}

We also show that a quasi-$d$-tilted dg algebra $B$ is $(d+1)$-tilted whenever $\Dfd(B)$ is triangle equivalent to $\D^b(\mod H)$ for some finite-dimensional hereditary algebra $H$ (see Proposition~\ref{prop:one-extra-layer}).

The paper is organized as follows. After the preliminaries in Section~\ref{sec:pre}, we characterize hereditary $t$-structures in terms of the global dimensions of their extended hearts in Section~\ref{sec:gdim}. Section~\ref{sec:sil-on-here} studies silting objects over hereditary abelian categories and the split $s$-torsion pairs they induce. Section~\ref{sec:shod} characterizes quasi-$d$-tilted and $d$-tilted dg algebras via shod $s$-torsion pairs. Section~\ref{sec:piecewise-hereditary} gives the strong global dimension criteria for piecewise hereditary and quasi-$d$-tilted dg algebras.

%===============================================================%
\subsection*{Convention}
%===============================================================%

Throughout this paper, $\k$ is a field. All algebras and dg categories are over $\k$. All additive categories and additive functors under consideration are $\k$-linear. All dg algebras and dg modules are $\mathbb{Z}$-graded, with differentials of degree $1$. All dg modules are right dg modules. All algebras and dg algebras are associative and unital. We regard ordinary algebras as dg algebras concentrated in degree zero. Algebra and dg algebra homomorphisms preserve the unit, and all modules and dg modules are unital. All dg algebras considered in this paper are assumed to be non-acyclic. All subcategories of categories are assumed to be full and closed under isomorphisms. 

For a class $\X$ of objects in an additive category, $\add\X$ denotes the subcategory of direct summands of finite direct sums of objects in $\X$. For a single object $X$, we write $\add X$ for $\add\{X\}$.

The shift functor in a triangulated category is denoted by $[1]$. For subcategories $\X$ and $\Y$ of a triangulated category $\huaD$, we write $\Hom_{\huaD}(\X,\Y)=0$ if $\Hom_{\huaD}(X,Y)=0$ for all $X\in\X$ and $Y\in\Y$. We set
\[\X*\Y:=\left\{Z\in \huaD \ \vert \ \text{there exists a triangle} \ X\rightarrow Z\rightarrow Y\rightarrow X[1]\ \text{with} \ X\in\X\ \text{and} \ Y\in\Y\right\}.\]
A subcategory $\huaC$ of $\huaD$ is called \emph{thick} if it is a triangulated subcategory of $\huaD$ and closed under direct summands. For any object $X$ of $\huaD$, we denote by $\thick(X)$ the smallest thick subcategory of $\huaD$ containing $X$.

An abelian category $\Hh$ is called \emph{Ext-finite} if both $\Hom_{\Hh}(X,Y)$ and $\Ext_{\Hh}^1(X,Y)$ are finite-dimensional for any objects $X,Y\in\Hh$. 

%===============================================================%
\section{Preliminaries}\label{sec:pre}
%===============================================================%

%===============================================================%
\subsection{\texorpdfstring{$s$}{s}-torsion pairs in extended hearts}\label{subsec:extheart}
%===============================================================%

Let $(\huaD^{\leq 0},\huaD^{\geq 0})$ be a bounded $t$-structure on a triangulated category $\huaD$, with cohomology functors $H^i$. For integers $a\leq b$, set
\[\huaD^{[a,b]}:=\{X\in\huaD\mid H^i(X)=0\ \text{for all $i\notin [a,b]$}\}.\]
This subcategory is closed under extensions and hence is an extriangulated category in the sense of \cite{NakaokaPalu2019}. For a positive integer $d$, the \emph{$d$-extended heart} is defined to be $\eheart{d}{\huaD}$. For $d=1$, this is the usual heart.

A pair $(\T,\F)$ of subcategories of $\eheart{d}{\huaD}$ is called an \emph{$s$-torsion pair} \cite[Definition 3.1]{AdachiEnomotoTsukamoto} provided that 
\begin{itemize}
    \item $\Hom_{\huaD}(\T,\F)=0$,
    \item $\eheart{d}{\huaD}=\T*\F$, and
    \item $\Hom_{\huaD}(\T,\F[-1])=0$.
\end{itemize}
An $s$-torsion pair $(\T,\F)$ in $\eheart{d}{\huaD}$ is called \emph{functorially finite} if both $\T$ and $\F$ are functorially finite in $\eheart{d}{\huaD}$.

\begin{definition}\label{defn:split}
    An $s$-torsion pair $(\T,\F)$ in $\eheart{d}{\huaD}$ is called \emph{split} if 
    \[\Hom_{\huaD}(\F,\T[1])=0.\]
    Equivalently, every object in $\eheart{d}{\huaD}$ is isomorphic to a direct sum of an object in $\T$ and an object in $\F$.
\end{definition}

An $s$-torsion pair $(\T,\F)$ in $\eheart{d}{\huaD}$ induces a bounded $t$-structure
\[\tstr_{(\T,\F)}:=(\huaD^{\leq-d}*\T,\F[1]*\huaD^{\geq0}).\]
We denote its heart by $\Hh_{(\T,\F)}$. Its $d$-extended heart is $\F[d]*\T$, in which $(\F[d],\T)$ is an $s$-torsion pair \cite[Proposition~1.9 and Theorem~1.12]{Zhou}.

%If $\Hh$ is the heart of a $t$-structure on a Hom-finite triangulated category $\huaD$, then $\Hh$ is Ext-finite, since $\Ext^1_{\Hh}(X,Y)\cong\Hom_{\huaD}(X,Y[1])$ for all $X,Y\in\Hh$. 

%===============================================================%
\subsection{Dg enhancements and realization functors}
%===============================================================%

To compare dg endomorphism algebras after changing the hereditary heart, we will use realization equivalences that admit dg lifts. For a dg category $\mathscr C$, we write $\huaHom_{\mathscr C}(X,Y)$ for the morphism complex from $X$ to $Y$ and $\huaEnd_{\mathscr C}(X)$ for the dg endomorphism algebra of $X$.

Let $\mathscr C$ and $\mathscr C'$ be two dg categories. A dg functor $F\colon\mathscr C\to\mathscr C'$ is called a \emph{quasi-equivalence} if, for all $X,Y\in\mathscr C$, the induced morphism of complexes
\[F_{X,Y}\colon\huaHom_{\mathscr C}(X,Y)\rightarrow\huaHom_{\mathscr C'}(FX,FY)\]
is a quasi-isomorphism, and the induced functor $H^0(F)\colon H^0(\mathscr C)\rightarrow H^0(\mathscr C')$ is essentially surjective; see \cite[Section~2.3]{KellerDG}. Following \cite[Section~4]{KellerDG}, we denote by $\mathrm{Hqe}$ the localization of the category of small dg categories at quasi-equivalences. For small dg categories $\mathscr C$ and $\mathscr C'$, a \emph{dg quasi-functor} $\Phi\colon\mathscr C\to\mathscr C'$ is a morphism in $\mathrm{Hqe}$. It can be represented by a roof of dg functors
\begin{equation}\label{eq:roof}
    \mathscr C\xleftarrow{q}\mathscr Q\xrightarrow{G}\mathscr C',
\end{equation}
where $q$ is a quasi-equivalence. The roof induces a functor
\[
H^0(\Phi)=H^0(G)\circ H^0(q)^{-1}\colon H^0(\mathscr C)\rightarrow H^0(\mathscr C'),
\]
which is well-defined up to natural isomorphism. If $\mathscr C$ and $\mathscr C'$ are pretriangulated, then $H^0(\Phi)$ is a triangle functor. 

A \emph{dg enhancement} of a triangulated category $\huaD$ is a pair $(\mathscr C,\epsilon)$ consisting of a pretriangulated dg category $\mathscr C$ and a triangle equivalence $\epsilon\colon H^0(\mathscr C)\xrightarrow{\sim}\huaD$. A triangulated category $\huaD$ is algebraic if and only if it admits a dg enhancement; see \cite[Sections~3.6 and 4.5]{KellerDG}. Every essentially small algebraic triangulated category admits a small dg enhancement.

Let $F\colon\huaD\to\huaD'$ be a triangle functor between two triangulated categories, and fix small dg enhancements $\varepsilon\colon H^0(\mathscr C)\xrightarrow{\sim}\huaD$ and $\varepsilon'\colon H^0(\mathscr C')\xrightarrow{\sim}\huaD'$. A \emph{dg lift} \cite[Definition 2.4]{Lor2} of $F$ with respect to these enhancements is a dg quasi-functor $\Phi\colon\mathscr C\to\mathscr C'$ together with a natural isomorphism of triangle functors $\varepsilon'\circ H^0(\Phi)\cong F\circ\varepsilon$. 

Two dg algebras $B$ and $C$ are called \emph{quasi-isomorphic}, denoted by $B\qis C$, if they are connected by a finite zigzag of quasi-isomorphisms of dg algebras.

\begin{lemma}\label{lem:dg-morita}
    Let $\mathscr C$ and $\mathscr C'$ be small pretriangulated dg categories, and let 
	\[
    F:H^0(\mathscr C)\xrightarrow{\sim}H^0(\mathscr C')
	\]
	be a triangle equivalence admitting a dg lift $\Phi$. Then $\Phi$ is an isomorphism in $\mathrm{Hqe}$. Moreover, for any $X\in\mathscr C$, we have
	\[
	\huaEnd_{\mathscr C}(X)\qis\huaEnd_{\mathscr C'}(F(X)).
	\]
\end{lemma}

\begin{proof}
	Choose a roof $(q,G)$ representing $\Phi$ as in \eqref{eq:roof}. Since $\mathscr C$ is pretriangulated, so is $\mathscr Q$. Since $H^0(G)\cong F\circ H^0(q)$ is an equivalence, $G$ is a quasi-equivalence by \cite[Lemma~3.1]{Chenchen}. Then $\Phi$ is an isomorphism in $\mathrm{Hqe}$. Since $q$ is a quasi-equivalence, there exists $Z\in\mathscr Q$ such that $q(Z)\cong X$ in $H^0(\mathscr C)$. Then $G(Z)\cong F(X)$ in $H^0(\mathscr C')$. The quasi-equivalences $q$ and $G$ induce quasi-isomorphisms between the corresponding dg endomorphism algebras:
	\[
	\huaEnd_{\mathscr C}(q(Z))\xleftarrow{q}\huaEnd_{\mathscr Q}(Z)\xrightarrow{G}\huaEnd_{\mathscr C'}(G(Z)).
	\]
    By \cite[Proposition~8.3(a)]{ELO}, the dg algebra $\huaEnd_{\mathscr C}(q(Z))$ (resp. $\huaEnd_{\mathscr C'}(G(Z))$) is quasi-isomorphic to $\huaEnd_{\mathscr C}(X)$ (resp. $\huaEnd_{\mathscr C'}(F(X))$). Hence, we obtain $\huaEnd_{\mathscr C}(X)\qis\huaEnd_{\mathscr C'}(F(X))$.
\end{proof}

We recall from \cite[Section~3.1]{BBD} the definition of realization functors. Let $\Hh$ be the heart of a bounded $t$-structure on a triangulated category $\huaD$. A \emph{realization functor} is a triangle functor $\D^b(\Hh)\to\huaD$ such that it restricts to the inclusion $\Hh\hookrightarrow\huaD$. If a realization functor is an equivalence, we call it a \emph{realization equivalence}.

For an essentially small abelian category $\mathcal A$, let $\D^b_{\mathrm{dg}}(\mathcal A)$ denote the standard dg enhancement of $\D^b(\mathcal A)$ obtained, after choosing a small model for $\mathcal A$, as the Drinfeld dg quotient of the dg category of bounded complexes by its full dg subcategory of acyclic complexes. The dg category $\D^b_{\mathrm{dg}}(\mathcal A)$ is pretriangulated and admits a canonical triangle equivalence $H^0(\D^b_{\mathrm{dg}}(\mathcal A))\simeq \D^b(\mathcal A)$, where $\D^b(\mathcal A)$ is the bounded derived category of $\mathcal A$. For $X\in\D^b(\mathcal A)$, choose a representative $\widetilde{X}\in\D^b_{\mathrm{dg}}(\mathcal A)$ and define
\begin{equation}\label{eq:RHom}
    \REnd_{\mathcal A}(X):=\huaEnd_{\D^b_{\mathrm{dg}}(\mathcal A)}(\widetilde{X}).
\end{equation}
Its quasi-isomorphism class is independent of the choice of $\widetilde{X}$.

In all applications below, the triangulated category to which we apply Lemma~\ref{lem:real-lift} is thickly generated by a single object and is therefore essentially small.

\begin{lemma}\label{lem:real-lift}
	Let $(\mathscr C,\varepsilon)$ be a small dg enhancement of a triangulated category $\huaD$, and let $\Hh$ be the heart of a bounded $t$-structure on $\huaD$. Then there exists a realization functor
	\[
	\real\colon \D^b(\Hh)\rightarrow\huaD
	\]
	admitting a dg lift $\Phi\colon\D^b_{\mathrm{dg}}(\Hh)\to\mathscr{C}$. If some realization functor $\D^b(\Hh)\to\huaD$ is full, then $\real$ is an equivalence. In this case, for any $X\in\D^b(\Hh)$ and any $Y\in\mathscr C$ such that $\varepsilon(Y)\cong\real(X)$, we have
	\[
	\REnd_{\Hh}(X)\qis\huaEnd_{\mathscr C}(Y).
	\]
\end{lemma}

\begin{proof}
	Since the heart $\Hh$ is extension-closed in $\huaD$ and satisfies $\Hom_{\huaD}(\Hh,\Hh[i])=0$ for all $i<0$, by \cite[Proposition~3.10]{Lor2}, there exists a realization functor $\real$ admitting a dg lift $\Phi$ with respect to the given enhancements.
    
    If some realization functor $\D^b(\Hh)\to\huaD$ is full, then every realization functor for this $t$-structure is an equivalence by \cite[Corollary~2.8]{ChenHanZhou} and the paragraph following it. In particular, $\real$ is an equivalence. The remaining assertions follow from Lemma~\ref{lem:dg-morita}.
\end{proof}

%===============================================================%
\subsection{Differential graded algebras and extended module categories}
%===============================================================%

Let $B$ be a dg algebra. We call $B$ \emph{non-positive} if $B^i=0$ for all $i>0$, and \emph{connective} if $H^i(B)=0$ for all $i>0$. Following Mochizuki~\cite[Definition~1.1(2)]{Moc26}, we call $B$ \emph{$d$-truncated} if $H^i(B)=0$ for all $i\leq -d$. We call $B$ \emph{proper} if its total cohomology is finite-dimensional.

We use the following notation.
\begin{itemize}
    \item $\D(B)$ is the derived category of right dg $B$-modules, 
    \item $\Dfd(B)$ is the subcategory of $\D(B)$ consisting of objects with finite-dimensional total cohomology, and 
    \item $\per(B)=\thick_{\D(B)}(B)$ is the perfect derived category of $B$. 
\end{itemize}

Suppose that $B$ is connective. The canonical truncation $\sigma^{\leq 0}B$ is a non-positive dg algebra, and the inclusion $\iota_B\colon \sigma^{\leq 0}B\to B$ is a quasi-isomorphism. Restriction of scalars along $\iota_B$ induces a triangle equivalence $\D(B)\xrightarrow{\sim}\D(\sigma^{\leq 0}B)$, which restricts to triangle equivalences on the perfect and finite-dimensional derived categories.

The canonical bounded $t$-structure $(\Dfd(B)^{\leq 0},\Dfd(B)^{\geq 0})$ on $\Dfd(B)$ is given by
\[\Dfd(B)^{\leq 0}=\{X\in\Dfd(B)\mid H^i(X)=0\ \text{for all $i>0$}\},\]
\[\Dfd(B)^{\geq 0}=\{X\in\Dfd(B)\mid H^i(X)=0\ \text{for all $i<0$}\}.\]
Its $d$-extended heart is called the \emph{$d$-extended module category} of $B$ and is denoted by
\[
\emod{d}{B}:=\eheart{d}{\Dfd(B)}=\left\{X\in\Dfd(B)\ \middle|\ H^i(X)=0, \forall i\notin[-d+1,0]\right\}.
\]
If $B$ is also proper, then $B\in\Dfd(B)$ and hence $\per(B)\subseteq\Dfd(B)$. In this case, both categories are Hom-finite and Krull-Schmidt.

For a dg algebra $B$, let $\Ddg(B)$ denote the Drinfeld dg quotient of the dg category $C_{\mathrm{dg}}(B)$ of right dg $B$-modules by its full dg subcategory of acyclic modules. For $X\in\D(B)$, choose a representative $\widetilde X\in\Ddg(B)$ and define
\[
  \REnd_B(X):=\huaEnd_{\Ddg(B)}(\widetilde X).
\]
Its quasi-isomorphism class is independent of the choice of $\widetilde X$. If $Q$ is a $K$-projective dg $B$-module representing $X$, then
\[
  \REnd_B(X)\qis\huaEnd_{C_{\mathrm{dg}}(B)}(Q).
\]

Two dg algebras $B$ and $C$ are called \emph{dg Morita equivalent} if there exists $P\in\per(B)$ such that $\thick(P)=\per(B)$ and $C\qis\REnd_B(P)$; see \cite[Theorem~3.11]{KellerDG}. In this case, dg Morita theory yields a triangle equivalence $\D(C)\xrightarrow{\sim}\D(B)$ which restricts to triangle equivalences on the perfect and finite-dimensional derived categories.

%===============================================================%
\section{Global dimensions and hereditary \texorpdfstring{$t$}{t}-structures}\label{sec:gdim}
%===============================================================%

Throughout this section, let $\huaD$ be a non-zero triangulated category.

\begin{definition}\label{def:homological-dims}
Let $\huaC$ be a subcategory of $\huaD$. Following \cite[Definition~4.1]{MSSS13}, for each $X\in\huaC$, define its \emph{$\huaC$-projective dimension} and \emph{$\huaC$-injective dimension} respectively by
\begin{align*}
    \pd_{\huaC}X & :=\min\{r\geq0\mid\Hom_{\huaD}(X,Z[n])=0,\ \forall Z\in\huaC,\ \forall n>r\},\\
	\id_{\huaC}X & :=\min\{r\geq0\mid\Hom_{\huaD}(Z,X[n])=0,\ \forall Z\in\huaC,\ \forall n>r\}.
\end{align*}
Define $\pd_{\huaC}X=\infty$ (resp.\ $\id_{\huaC}X=\infty$) if no such integer $r$ exists. For a subcategory $\X$ of $\mathcal{C}$, we define
\[\pd_{\huaC}\X=\sup_{X\in\X}\pd_{\huaC}X\ \text{and}\ \id_{\huaC}\X=\sup_{X\in\X}\id_{\huaC}X.\]
By \cite[Lemma~4.2(b)]{MSSS13}, we have $\pd_{\huaC}\huaC=\id_{\huaC}\huaC$. We call their common value the \emph{global dimension of $\huaC$ in $\huaD$} and denote it by $\gl_{\huaD}\huaC$. Equivalently, for each $r\geq 0$, we have
\[
\gl_{\huaD}\huaC\leq r\Longleftrightarrow\Hom_{\huaD}(\huaC,\huaC[n])=0 \text{ for all } n>r.
\]
When the ambient category is clear, we simply write $\gl\huaC$ for $\gl_{\huaD}\huaC$.
\end{definition}

Let $\tstr=(\huaD_{\tstr}^{\leq 0},\huaD_{\tstr}^{\geq 0})$ be a bounded $t$-structure on $\huaD$. We denote its heart by
$\Hh_{\tstr}:=\huaD_{\tstr}^{\leq 0}\cap\huaD_{\tstr}^{\geq 0}$ and its $d$-extended heart by
\[\eheart{d}{\huaD_{\tstr}}:=\huaD_{\tstr}^{\geq -d+1}\cap\huaD_{\tstr}^{\leq 0}=\Hh_{\tstr}[d-1]*\cdots*\Hh_{\tstr}[1]*\Hh_{\tstr}.\]
The quantity $\gl\Hh_{\tstr}$ is the global dimension of the bounded $t$-structure $\tstr$ in the sense of \cite[Definition~3.3]{CLZ}; cf. also \cite[Section~3.1]{Q} and \cite[Definition~2.1]{Lor1}.

\begin{lemma}\label{lem:extend-gl}
    We have
    $\gl\eheart{d}{\huaD_{\tstr}}=\gl\Hh_{\tstr}+d-1$.
\end{lemma}

\begin{proof}
	Let $g=\gl\Hh_{\tstr}$. If $g=\infty$, the inclusion $\Hh_{\tstr}\subseteq\eheart{d}{\huaD_{\tstr}}$ implies $\gl\eheart{d}{\huaD_{\tstr}}=\infty$. 
    
    Suppose that $g<\infty$. For any $M,N\in \Hh_{\tstr}$, $0\leq r,s\leq d-1$, and $n>g+d-1$, we have $\Hom_{\huaD}(M[r],N[s+n])\cong\Hom_{\huaD}(M,N[n+s-r])=0$, since $n+s-r\ge n-(d-1)>g$. It follows from $\eheart{d}{\huaD_{\tstr}}=\Hh_{\tstr}[d-1]*\cdots*\Hh_{\tstr}[1]*\Hh_{\tstr}$ that $\Hom_{\huaD}(X,Y[n])=0$ for any $X,Y\in \eheart{d}{\huaD_{\tstr}}$. Hence $\gl\eheart{d}{\huaD_{\tstr}}\leq g+d-1$.
	
	On the other hand, there exist $M,N\in\Hh_{\tstr}$ such that $\Hom_{\huaD}(M,N[g])\ne0$. Thus, we have $\Hom_{\huaD}(M[d-1],N[g+d-1])\cong\Hom_{\huaD}(M,N[g])\neq 0$. Since $M[d-1], \ N\in\eheart{d}{\huaD_{\tstr}}$, we obtain $\gl\eheart{d}{\huaD_{\tstr}}\geq g+d-1$. Combining the two inequalities, we conclude that $\gl\eheart{d}{\huaD_{\tstr}}=g+d-1$ as required.
\end{proof}

%In the special case $\huaD=\D^b(\A)$ for an abelian category $\A$, we write $\extend{d}{\A}$ for the $d$-extended heart of the canonical $t$-structure. In particular, if $\A$ is hereditary, then $\gl(\extend{d}{\A})$ equals $d-1$ if $\A$ is semisimple and $d$ otherwise.

%\begin{remark}
%If $\A$ is semisimple, then $\gl(\extend{d}{\A})=d-1$. If $\A$ is hereditary and not semisimple, then $\gl(\extend{d}{\A})=d$. For example, the category $\mathrm{coh}\mathbb{X}$ is hereditary and not semisimple, where $\mathbb{X}$ is a weighted projective line. Consequently, $\gl (d\text{-}\mathrm{coh}\mathbb{X})=d$.
%\end{remark}

Let $B$ be a proper connective dg algebra. The quantity $\gl(\emod{1}{B})$ agrees with the global dimension $\gl B$ defined in \cite[Proposition-Definition~3.3]{Tomonaga}. Hence, by \cite[Proposition~3.6]{Tomonaga} and Lemma~\ref{lem:extend-gl} (cf. also \cite[Proposition 2.5]{Moc26}), we have the following result.

\begin{lemma}\label{lem:Dfd-per}
	Let $B$ be a proper connective dg algebra. Then $\gl(\emod{d}{B})<\infty$ if and only if $\Dfd(B)=\per(B)$.
\end{lemma}

A bounded $t$-structure $\tstr$ on a triangulated category $\huaD$ is called \emph{hereditary} \cite[Section~2.1]{CR} if $\gl\Hh_{\tstr}\leq1$. The following useful lemma follows from \cite[Theorem~1.1]{Hubery}.

\begin{lemma}\label{lem:hereditary-real}
	Let $\tstr$ be a hereditary $t$-structure on a triangulated category $\huaD$ with its heart $\Hh_{\tstr}$. Then the abelian category $\Hh_{\tstr}$ is hereditary, and there exists a realization equivalence $\D^b(\Hh_{\tstr})\to\huaD$.
\end{lemma}

We recall the following condition on a $t$-structure in order to treat the two cases $(D_1)$ and $(D_2)$ shown in Remark~\ref{rmk:twocases} uniformly. A $t$-structure $\tstr=(\huaD_{\tstr}^{\leq 0},\huaD_{\tstr}^{\geq 0})$ is \emph{$(d-1)$-complicial} \cite[Definition~3.8]{Plogmann} if for every $X\in\huaD_{\tstr}^{\leq 0}$, there is a morphism $f:P\to X$ with $P\in\eheart{d}{\huaD_{\tstr}}$ such that $H^0(f):H^0(P)\to H^0(X)$ is an epimorphism in $\Hh_{\tstr}$.

\begin{remark}\label{rmk:twocases}
    In each of the following two cases, the $t$-structure $\tstr$ is $(d-1)$-complicial \cite[Theorems~3.9 and 4.9]{Plogmann}.
    \begin{enumerate}
    \item[$(D_1)$] $\tstr$ is the canonical $t$-structure on $\D^b(\mathcal A)$ for an abelian category $\mathcal{A}$.
    \item[$(D_2)$] $\tstr$ is the canonical $t$-structure on $\Dfd(B)$ for a proper $d$-truncated connective dg algebra $B$.
    \end{enumerate} 
\end{remark}

In the terminology of \cite[Definition 3.1]{Plogmann}, the following lemma says that the $d$-extended heart of a $(d-1)$-complicial $t$-structure is $1$-generated; cf. also \cite[Theorems 3.2 and 3.9]{Plogmann}.

\begin{lemma}\label{lem:factorization}
	Let $\tstr$ be a $(d-1)$-complicial $t$-structure on a triangulated category $\huaD$. For any morphism $f\colon X\rightarrow Y[a+b]$ with $X,Y\in\eheart{d}{\huaD_{\tstr}}$ and $a,b\geq 1$, there exist an object $Z\in\eheart{d}{\huaD_{\tstr}}$ and morphisms $\alpha\colon X\to Z[a]$ and $\beta:Z\rightarrow Y[b]$ such that $f=\beta[a]\circ\alpha$.
\end{lemma}

\begin{proof}
	By induction on $a$, it suffices to prove the case $a=1$. Complete $f\colon X\to Y[b+1]$ to a triangle in $\huaD$:
    \[Y[b]\to W\xrightarrow{g} X\xrightarrow{f} Y[b+1].\]
    Since both $X$ and $Y[b]$ belong to $\huaD_{\tstr}^{\leq 0}$, we have $W\in\huaD_{\tstr}^{\leq 0}$. Thus, since $\tstr$ is $(d-1)$-complicial, there exists a morphism $h\colon P\to W$ with $P\in\eheart{d}{\huaD_{\tstr}}$ such that $H^0(h)\colon H^0(P)\to H^0(W)$ is an epimorphism. Applying the octahedral axiom to the composition $g\circ h\colon P\to X$, we obtain the following commutative diagram of triangles
    \[\xymatrix{
    &Y[b]\ar@{=}[r]\ar[d]&Y[b]\ar[d]\\
    P\ar[r]^{h}\ar@{=}[d]&W\ar[r]\ar[d]^{g}&N\ar[r]\ar[d]&P[1]\ar@{=}[d]\\
    P\ar[r]_{g\circ h}&X\ar[r]\ar[d]_{f}&Z[1]\ar[r]\ar[d]&P[1]\\
    &Y[b+1]\ar@{=}[r]&Y[b+1]
    }\]
    Therefore, we only need to show $Z\in\eheart{d}{\huaD_{\tstr}}$. Since $P$ belongs to $\eheart{d}{\huaD_{\tstr}}$ and $H^0(h)$ is an epimorphism, by the triangle in the second row of the diagram, we have $N\in\huaD_{\tstr}^{\leq -1}$. Hence, by the triangle in the third column, we have $Z[1]\in\huaD_{\tstr}^{\leq -1}$. On the other hand, by the triangle in the third row, we have $Z[1]\in\huaD_{\tstr}^{\geq -d}$. Thus, we have $Z\in\eheart{d}{\huaD_{\tstr}}$ as required.
\end{proof}

The following lemma will be used later. When $d=1$ and $m=n=1$, this recovers the result that every shod algebra has global dimension at most three \cite[II, Proposition~1.1]{HappelReitenSmalo}.

\begin{lemma}\label{lem:shod-bound}
	Let $B$ be a proper $d$-truncated connective dg algebra, and let $m,n$ be non-negative integers. If every indecomposable object $Z\in \emod{d}{B}$ satisfies either $\pd_{\emod{d}{B}}Z\leq m$ or $\id_{\emod{d}{B}}Z\leq n$, then $\gl (\emod{d}{B})\leq m+n+1$.
\end{lemma}

\begin{proof}
	For any morphism $f\colon X\rightarrow Y[N]$ with $X,Y\in \emod{d}{B}$ and $N\geq m+n+2$, by Remark~\ref{rmk:twocases} and Lemma~\ref{lem:factorization}, there exist an object $Z\in \emod{d}{B}$ and morphisms $\alpha\colon X\to Z[n+1]$ and $\beta\colon Z\rightarrow Y[N-n-1]$ such that $f=\beta[n+1]\circ\alpha$. Since $\emod{d}{B}$ is Krull-Schmidt, write $Z=\oplus_{j} Z_j$ with $Z_j$ indecomposable. If $\id_{\emod{d}{B}}Z_j\leq n$, then the component $X\rightarrow Z_j[n+1]$ of $\alpha$ is zero. If $\pd_{\emod{d}{B}}Z_j\leq m$, then the component $Z_j\rightarrow Y[N-n-1]$ of $\beta$ is zero since $N-n-1\geq m+1$. It follows that $f=0$. Therefore, $\gl (\emod{d}{B})\leq m+n+1$.
\end{proof}

\begin{proposition}\label{prop:here-equiv}
	Let $\tstr$ be a bounded $t$-structure on a triangulated category $\huaD$. Consider the following conditions:
    \begin{enumerate}[(a)]
    \item $\gl\Hh_{\tstr}\leq1$ (i.e., $\tstr$ is hereditary);
    
    \item $\gl\eheart{d}{\huaD_{\tstr}}\leq d$;

    \item $\Hom_{\huaD}(\eheart{d}{\huaD_{\tstr}},(\eheart{d}{\huaD_{\tstr}})[d+1])=0$;

    \item The abelian category $\Hh_{\tstr}$ is hereditary, and there exists a realization equivalence $\D^b(\Hh_{\tstr})\to\huaD$.
	\end{enumerate}
    We have $(a)\Longleftrightarrow (b) \Longleftrightarrow (d) \Longrightarrow (c)$. 
    
    If $\tstr$ is also $(d-1)$-complicial, then all four conditions are equivalent. In particular, in case ($D_1$) of Remark~\ref{rmk:twocases}, condition~(d) is equivalent to 
    \begin{enumerate}
        \item[($d_1$)] the abelian category $\mathcal A$ is hereditary;
    \end{enumerate}
    in case ($D_2$) of Remark~\ref{rmk:twocases}, condition~(d) is equivalent to 
    \begin{enumerate}
        \item[($d_2$)] $H^i(B)=0$ for all $i<0$, and $H^0(B)$ is a finite-dimensional hereditary algebra.
    \end{enumerate}
\end{proposition}

\begin{proof}
	The equivalence $(a)\Longleftrightarrow (b)$ follows from Lemma~\ref{lem:extend-gl}, and the equivalence $(a)\Longleftrightarrow (d)$ follows from Lemma~\ref{lem:hereditary-real}. The implication $(b)\Longrightarrow(c)$ follows from the definition. 
    
    We now show the implication $(c)\Longrightarrow(b)$ under the assumption that $\tstr$ is $(d-1)$-complicial. Assume $(c)$ holds. For any two objects $X,Y\in\eheart{d}{\huaD_{\tstr}}$ and any morphism $f\colon X\to Y[n]$ for some $n\geq d+2$, by Lemma~\ref{lem:factorization}, there exist an object $Z\in\eheart{d}{\huaD_{\tstr}}$ and morphisms $\alpha\colon X\to Z[d+1]$ and $\beta:Z\rightarrow Y[n-(d+1)]$ such that $f=\beta[d+1]\circ\alpha$. By $(c)$, we have $\alpha=0$, which implies $f=0$. Thus, $(b)$ holds.

    For case $(D_1)$, the implication $(d)\Longrightarrow(d_1)$ is trivial. Assume $(d_1)$ holds. Since the identity of $\D^b(\mathcal A)$ restricts to the inclusion $\mathcal A\hookrightarrow\D^b(\mathcal A)$, we obtain the implication $(d_1)\Longrightarrow(d)$.
    
    In case $(D_2)$, the inclusion $\sigma^{\leq 0}B\hookrightarrow B$ is a quasi-isomorphism, and $H^i(B)=0$ for all $i<0$ if and only if the canonical homomorphism $\sigma^{\leq 0}B\to H^0(B)$ is a quasi-isomorphism. The heart $\Hh_{\tstr}$ is equivalent to $\mod H^0(B)$; cf. \cite[Proposition~2.1]{LZ26}. The restriction along the canonical homomorphism $\sigma^{\leq 0}B\to H^0(B)$ induces a triangle functor $\Dfd(H^0(B))\to\Dfd(\sigma^{\leq 0}B)\simeq\Dfd(B)$, which is an equivalence if and only if the homomorphism $\sigma^{\leq 0}B\to H^0(B)$ is a quasi-isomorphism by \cite[Proposition~2.2]{LZ26}. Under the natural equivalence $\D^b(\Hh_{\tstr})\simeq\Dfd(H^0(B))$, this gives a realization functor for $\Hh_{\tstr}$. Note that this functor is an equivalence if and only if every realization functor for this heart is an equivalence; cf. \cite[Corollary~2.8]{ChenHanZhou} and the paragraph following it. Therefore, we obtain the equivalence between $(d)$ and $(d_2)$.
\end{proof}

%===============================================================%
\section{Silting objects over hereditary categories}\label{sec:sil-on-here}
%===============================================================%

Throughout this section, let $\Hh$ be a non-zero Ext-finite hereditary abelian category, and let $\D^b(\Hh)$ be the bounded derived category of $\Hh$. We first relate $(d+1)$-term silting objects in $\D^b(\Hh)$ to tilting objects in $d$-extended hereditary hearts, allowing a change of heart. We then study the homological properties of their $d$-truncated dg endomorphism algebras.

The canonical $t$-structure $(\D^b(\Hh)^{\leq 0},\D^b(\Hh)^{\geq 0})$ on $\D^b(\Hh)$ is given by
\[\D^b(\Hh)^{\leq 0}=\{X\in \D^b(\Hh)\mid H^i(X)=0\ \text{for all $i>0$}\},\]
\[\D^b(\Hh)^{\geq 0}=\{X\in \D^b(\Hh)\mid H^i(X)=0\ \text{for all $i<0$}\}.\]
Its $d$-extended heart is
\[\extend{d}{\Hh}=\Hh[d-1]*\cdots*\Hh[1]*\Hh.\]

Recall that an object $X$ in a triangulated category $\huaD$ is called \emph{silting} \cite{AI12} if it is presilting (i.e. $\Hom_{\huaD}(X,X[i])=0$ for all $i>0$) and $\thick(X)=\huaD$. 

\begin{definition}
    An object $\PP$ in      $\D^b(\Hh)$ is called \emph{$(d+1)$-term} if $\Hom(\PP,X[i])=0$ for all $X\in\Hh$ and all $i\notin\{0,1,\dots,d\}$.
\end{definition}

\begin{remark}\label{rmk:term}\ 

\begin{enumerate}[(1)]
    \item When $\Hh=\mod H$ for a finite-dimensional hereditary algebra $H$, an object $\PP\in\D^b(\Hh)$ is $(d+1)$-term if and only if it is isomorphic to a complex
    \[
    P^{-d}\rightarrow P^{-d+1}\rightarrow\cdots
    \rightarrow P^0
    \]
    of finitely generated projective $H$-modules concentrated in degrees $-d,\dots,0$.

    \item Every object of $\extend{d}{\Hh}$ is $(d+1)$-term, since $\Hh$ is hereditary.
\end{enumerate}
\end{remark}

The following lemma describes precisely how a $(d+1)$-term object in $\D^b(\Hh)$ can differ from an object of $\extend{d}{\Hh}$. Compare \cite[Lemma~4.14]{BuanZhouSilted} for the 2-term case.

\begin{lemma}\label{lem:decom}
    An object $\PP\in\D^b(\Hh)$ is $(d+1)$-term if and only if $\PP\cong\bigoplus_{r=0}^d \PP_r[r]$ for some $\PP_0,\cdots,\PP_d\in\Hh$ with $\PP_d$ projective in $\Hh$.
\end{lemma}

\begin{proof}
	Suppose that $\PP$ is $(d+1)$-term. Since $\Hh$ is hereditary, we have $\PP\cong\bigoplus_r \PP_r[r]$ with $\PP_r\in\Hh$. If $\PP_r\neq 0$, the projection $\PP\to \PP_r[r]$ is non-zero, so $r\in[0,d]$. Moreover, for every $X\in\Hh$, $\Hom(\PP_d[d],X[d+1])$ is a direct summand of $\Hom(\PP,X[d+1])=0$. Thus, $\PP_d$ is projective in $\Hh$.

    Conversely, $\bigoplus_{r=0}^{d-1}\PP_r[r]$ is $(d+1)$-term by Remark~\ref{rmk:term}(2), and so is $\PP_d[d]$ since $\PP_d$ is projective in $\Hh$.
\end{proof}

We now relate the tilting objects of Definition~\ref{def:tilt} to silting objects in $\D^b(\Hh)$.

\begin{lemma}\label{lem:tilt-silt}
    The tilting objects in $\extend{d}{\Hh}$ are precisely those silting objects in $\D^b(\Hh)$ that lie in $\extend{d}{\Hh}$.
\end{lemma}

\begin{proof}
    Let $T\in\extend{d}{\Hh}$ be silting in $\D^b(\Hh)$. For any $X\in\extend{d}{\Hh}$ satisfying $\Hom(T,X[i])=0$ for all $i\in\mathbb Z$, we have $\Hom(Y,X[i])=0$ for all $Y\in\thick(T)=\D^b(\Hh)$ and all $i\in\mathbb Z$. In particular, $\Hom(X,X)=0$, so $X=0$. Thus $T$ is tilting in $\extend{d}{\Hh}$. 
    
    Conversely, let $T$ be a tilting object in $\extend{d}{\Hh}$. Then $T$ is presilting and
    \[
    \{X\in\Hh\mid \Hom(T,X[i])=0
    \text{ for all }i\in\mathbb Z\}=0.
    \]
    By \cite[Proposition~2.13]{DaiFuPeng}, we have
    $\D^b(\Hh)/\thick(T)=0$.
    Hence $T$ is silting in $\D^b(\Hh)$.
\end{proof}

When $\Hh=\mod H$ for a finite-dimensional hereditary algebra $H$, our notion of a tilting object in $\emod{d}{H}$ coincides with that of a tilting extended module introduced in \cite[Definition~5.6]{WeiZhou}. This follows from Remark~\ref{rmk:term}, Lemma~\ref{lem:tilt-silt} and \cite[Proposition~4.3]{WeiZhou}.

\begin{remark}
    Recall that a silting object $T\in\D^b(\Hh)$ is called a tilting object of $\D^b(\Hh)$ if $\Hom(T,T[i])=0$ for all $i<0$. A tilting object in $\extend{d}{\Hh}$ need not satisfy this additional vanishing condition.    
\end{remark}

The following proposition characterizes when $\extend{d}{\Hh}$ admits a tilting object. Compare \cite[Corollary~4.15]{BuanZhouSilted}.

\begin{proposition}\label{prop:tilt-exist}
	The following are equivalent:
	\begin{enumerate}[(a)]
		\item $\Hh$ admits a tilting object;
		\item $\extend{d}{\Hh}$ admits a tilting object;
		\item $\D^b(\Hh)$ admits a silting object.
	\end{enumerate}
\end{proposition}

\begin{proof}
    By Lemma~\ref{lem:tilt-silt} for $d=1$, a tilting object of $\Hh$ is silting in $\D^b(\Hh)$. Since $\Hh\subseteq\extend{d}{\Hh}$, by Lemma~\ref{lem:tilt-silt} again, we obtain the implication $(a)\Longrightarrow(b)$. The implication $(b)\Longrightarrow(c)$ follows from Lemma~\ref{lem:tilt-silt}, and $(c)\Longrightarrow(a)$ follows from \cite[Theorem~1.1]{DaiFu}.
\end{proof}

\begin{remark}
    Assume that $\k$ is algebraically closed and $\Hh$ is connected. If $\extend{d}{\Hh}$ admits a tilting object, then so does $\Hh$ by Proposition~\ref{prop:tilt-exist}. Happel's classification \cite[Theorem~3.1]{HappelClassification} then implies that $\Hh$ is derived equivalent to $\mod A$ for a finite-dimensional hereditary $\k$-algebra $A$ or to $\coh\mathbb X$ for a weighted projective line $\mathbb X$.
\end{remark}

By Lemma~\ref{lem:decom}, a $(d+1)$-term silting object $\PP$ may have a non-zero direct summand in $\Hh[d]$ and hence lie outside $\extend{d}{\Hh}$. Its dg endomorphism algebra $\REnd_{\Hh}(\PP)$ is proper and connective, and its cohomology is concentrated in $[-d,0]$. Thus $\REnd_{\Hh}(\PP)$ is $d$-truncated if and only if $\Hom(\PP,\PP[-d])=0$.

The following proposition shows that this condition allows a change of hereditary heart under which $\PP$ becomes a tilting object in a $d$-extended heart, while preserving its dg endomorphism algebra up to quasi-isomorphism. Compare \cite[Theorem~3.3(a)(i)]{BMRRT} and \cite[Theorem~1.2]{Wr}.

\begin{proposition}\label{prop:compression}
	Let $\PP$ be a $(d+1)$-term silting object in $\D^b(\Hh)$ satisfying
    \[\Hom(\PP,\PP[-d])=0.\]
    Then there exists an Ext-finite hereditary heart $\Hh'$ in $\D^b(\Hh)$, together with a realization equivalence
	\[\real\colon \D^b(\Hh')\xrightarrow{\sim} \D^b(\Hh),\]
	which admits a dg lift. The object $\widetilde{\PP}:=\real^{-1}(\PP)$ is tilting in $\extend{d}{\Hh'}$ and $\REnd_{\Hh'}(\widetilde{\PP})\qis\REnd_{\Hh}(\PP)$. 
    
    Moreover, if there exists an exact equivalence $\Hh\simeq\mod H$ with $H$ a finite-dimensional hereditary algebra, then there exists an exact equivalence $\Hh'\simeq\mod H'$ for some finite-dimensional hereditary algebra $H'$.
\end{proposition}

\begin{proof}
	By Lemma \ref{lem:decom}, $\PP\cong\bigoplus_{r=0}^{d}\PP_r[r]$ with $\PP_r\in\Hh$ for all $r$ and $\PP_d$ projective in $\Hh$. Then 
    \[\Hom_{\Hh}(\PP_0,\PP_d)\cong\Hom_{\D^b(\Hh)}(\PP,\PP[-d])=0.\]
    Let $\V$ be the subcategory of $\Hh$ consisting of subobjects of finite direct sums of copies of $\PP_d$, and let $\U=\{X\in\Hh\mid\Hom_{\Hh}(X,V)=0 \text{ for all } V\in\V\}$. Since $\Hh$ is hereditary, every object of $\V$ is projective. For any indecomposable object $X\in\Hh$ not belonging to $\U$, there exists a non-zero morphism $f\colon X\to V$ with $V\in\V$. As $\V$ is closed under subobjects, $\operatorname{im}f\in\V$ is projective and hence a non-zero direct summand of $X$. Thus $X\cong\operatorname{im}f\in\V$. Since $\Hh$ is Krull-Schmidt, it follows that $(\U,\V)$ is a split torsion pair in $\Hh$. See also \cite[Lemma~4]{NicSao}.
    
    Let $\Hh'=\V[1]*\U$ be the heart of the induced $t$-structure. For any $i\geq 2$, we have $\Hom_{\D^b(\Hh)}(\V[1],\V[1][i])=0$, $\Hom_{\D^b(\Hh)}(\U,\U[i])=0$ and $\Hom_{\D^b(\Hh)}(\U,\V[1][i])=0$, since $\Hh$ is hereditary. Since every object in $\V$ is projective, we also have $\Hom_{\D^b(\Hh)}(\V[1],\U[i])=0$. Hence, we obtain $\Hom_{\D^b(\Hh)}(\Hh',\Hh'[i])=0$ for all $i\geq 2$. Hence the induced $t$-structure is hereditary. See also \cite[p.~320]{ReiVan}.
    
    Since $\D^b(\Hh)$ is Hom-finite, the abelian category $\Hh'$ is Ext-finite. By Lemmas~\ref{lem:hereditary-real} and~\ref{lem:real-lift}, $\Hh'$ is hereditary and there exists a realization equivalence
    \[\real\colon \D^b(\Hh')\xrightarrow{\sim}\D^b(\Hh)\]
	admitting a dg lift.
    
    Since $\Hom_{\Hh}(\PP_0,\PP_d)=0$, we have $\PP_0\in\U$ and $\PP_d\in\V$. Note that, for any $1\leq r\leq d-1$, we have $\PP_r[r]\in\U[r]*\V[r]$. Hence, we have
    \[\PP\cong\bigoplus_{r=0}^d\PP_r[r]\in\V[d]*(\U[d-1]*\V[d-1])*\cdots*(\U[1]*\V[1])*\U=\Hh'[d-1]*\cdots*\Hh'.\]
    Thus $\widetilde{\PP}=\real^{-1}(\PP)$ belongs to $\extend{d}{\Hh'}$. Since $\real$ is a triangle equivalence, $\widetilde{\PP}$ is silting in $\D^b(\Hh')$. By Lemma~\ref{lem:tilt-silt}, it is therefore a tilting object in $\extend{d}{\Hh'}$. By Lemma~\ref{lem:real-lift}, we have $\REnd_{\Hh'}(\widetilde{\PP})\qis\REnd_{\Hh}(\PP)$.
    
    Moreover, assume that there exists an exact equivalence $\Hh\simeq\mod H$ with $H$ a finite-dimensional hereditary algebra. By \cite[Theorem]{Smalo1984}, $(\U,\V)$ is functorially finite. Thus, by \cite[Theorem~0.5]{AIR14} and \cite[Theorem~2.3]{BuanZhouSilting}, $\Hh'$ is equivalent to $\mod H'$ for some finite-dimensional algebra $H'$. Since $\Hh'$ is hereditary, $H'$ is hereditary.
\end{proof}

\begin{corollary}\label{cor:silt-trun}
    Let $\PP$ be a $(d+1)$-term silting object in $\D^b(\Hh)$. Then $\REnd_{\Hh}(\PP)$ is quasi-$d$-tilted if and only if it is $d$-truncated.

    If, in addition, $\Hh\simeq\mod H$ for some finite-dimensional hereditary algebra $H$, then $\REnd_{\Hh}(\PP)$ is $d$-tilted if and only if it is $d$-truncated.
\end{corollary}

\begin{proof}
    Every quasi-$d$-tilted dg algebra is $d$-truncated,
    since $\Hom(T,T[i])=0$ for all $i\leq-d$ whenever
    $T$ lies in a $d$-extended heart.
    Conversely, if $\REnd_{\Hh}(\PP)$ is $d$-truncated, then
    $\Hom(\PP,\PP[-d])=0$.
    Both assertions now follow from
    Proposition~\ref{prop:compression}.
\end{proof}

Let $\PP$ be a $(d+1)$-term silting object in $\D^b(\Hh)$. We define its \emph{$d$-truncated dg endomorphism algebra} by
\[
    \eend{d}{}(\PP):=\sigma^{\geq -d+1}\sigma^{\leq 0}\REnd_{\Hh}(\PP),
\]
where $\sigma^{\geq -d+1}$ and $\sigma^{\leq 0}$ denote canonical truncations. The quasi-isomorphism class of $\eend{d}{}(\PP)$ depends only on the isomorphism class of $\PP$ in $\D^b(\Hh)$. When $\REnd_{\Hh}(\PP)$ is $d$-truncated, the canonical maps
\[
\REnd_{\Hh}(\PP)\leftarrow \sigma^{\leq0}\REnd_{\Hh}(\PP)\rightarrow \eend{d}{}(\PP)
\]
are quasi-isomorphisms. The next theorem also applies when $H^{-d}(\REnd_{\Hh}(\PP))\neq0$.

\begin{theorem}\label{thm:silt-shod}
    Let $\PP$ be a $(d+1)$-term silting object in $\D^b(\Hh)$, and let $B=\eend{d}{}(\PP)$. Then $B$ is a proper $d$-truncated
    non-positive dg algebra, and $\emod{d}{B}$ admits a split $s$-torsion pair $(\X(\PP),\Y(\PP))$ such that $\id_{\emod{d}{B}}\left(\X(\PP)\right)\leq d$ and $\pd_{\emod{d}{B}}\left(\Y(\PP)\right)\leq d$.
\end{theorem}

\begin{proof}
    Let 
    \[\D(\PP)^{\leq0}=\{X\in\D^b(\Hh)\mid \Hom(\PP,X[i])=0\ \text{for all $i>0$}\},\]
    \[\D(\PP)^{\geq0}=\{X\in\D^b(\Hh)\mid \Hom(\PP,X[i])=0\ \text{for all $i<0$}\}.\]
    Then $(\D(\PP)^{\leq0},\D(\PP)^{\geq0})$ is a bounded $t$-structure on $\D^b(\Hh)$; cf. \cite[Section~4.3]{DaiFu}. By definition, its $d$-extended heart is
    \[\eheart{d}{\D(\PP)}:=\{X\in \D^b(\Hh)\mid\Hom(\PP,X[i])=0\quad\forall i\notin[-d+1,0]\}.\]
    By construction, we have $\D^b(\Hh)^{\leq -d}\subseteq \D(\PP)^{\leq 0}\subseteq \D^b(\Hh)^{\leq 0}$. Hence, by \cite[Proposition~1.9]{Zhou}, we obtain an $s$-torsion pair 
    \[(\T(\PP),\F(\PP)):=(\D(\PP)^{\leq 0}\cap\extend{d}{\Hh},\D(\PP)^{\geq 1}\cap\extend{d}{\Hh})\]
    in $\extend{d}{\Hh}$. By \cite[Theorem~1.12]{Zhou}, $(\F(\PP)[d],\T(\PP))$ is an $s$-torsion pair in $\eheart{d}{\D(\PP)}$. Since $\Hh$ is hereditary, by Proposition~\ref{prop:here-equiv}, we have $\Hom_{\D^b(\Hh)}(\extend{d}{\Hh},(\extend{d}{\Hh})[d+1])=0$. In particular, $\Hom_{\D^b(\Hh)}(\T(\PP),\F(\PP)[d+1])=0$. Thus, $(\F(\PP)[d],\T(\PP))$ is a split $s$-torsion pair in $\eheart{d}{\D(\PP)}$.

    Let $\Gamma=\sigma^{\leq 0}\REnd_{\Hh}(\PP)$. Then the inclusion $\Gamma\to\REnd_{\Hh}(\PP)$ is a quasi-isomorphism of dg algebras, and hence induces an equivalence $\per(\Gamma)\simeq\per(\REnd_{\Hh}(\PP))$. Since $\Hh$ is hereditary and Ext-finite, $\REnd_{\Hh}(\PP)$ is proper. Hence $\Gamma$ and $B$ are proper as well. By construction, $B$ is non-positive and $d$-truncated. 
    
    Since $\thick(\PP)=\D^b(\Hh)$, by \cite[Theorem~3.8(b)]{KellerDG}, there exists a triangle equivalence
    \[
    F=\RHom_{\Hh}(\PP,-)\colon\D^b(\Hh)\xrightarrow{\sim}\per(\REnd_{\Hh}(\PP))\simeq\per(\Gamma).
    \]
    By Proposition~\ref{prop:tilt-exist}, $\Hh$ admits a tilting object $T_0$. The algebra $A=\End_{\Hh}(T_0)$ has global dimension at most two by \cite[Chapter~II, Proposition~2.2]{HappelReitenSmalo}. Since $F(T_0)$ is a tilting object in $\per(\Gamma)$ with endomorphism algebra isomorphic to $A$, we have $\REnd_{\Gamma}(F(T_0))\qis A$. Thus $\Gamma$ and $A$ are dg Morita equivalent by definition. Hence $\per(A)=\Dfd(A)$ implies $\per(\Gamma)=\Dfd(\Gamma)$.
    
    Let $p\colon\Gamma\to B$ be the canonical projection, and let $p_*\colon\D(B)\to\D(\Gamma)$ be the restriction functor along $p$. Since restriction along $p$ preserves the underlying complexes of $\k$-vector spaces, we obtain a triangle functor 
    \[\widetilde{R}:=F^{-1}\circ\left.p_*\right|_{\Dfd(B)}\colon \Dfd(B)\rightarrow\D^b(\Hh).\]
    By \cite[Proposition~2.1]{LZ26}, $\widetilde{R}$ restricts to an equivalence
    \[R\colon\emod{d}{B}\xrightarrow{\sim}\eheart{d}{\D(\PP)}.\]
    Moreover, for any two objects $X$ and $Y$ in $\emod{d}{B}$, we have functorial isomorphisms
    \begin{equation}\label{eq:isos}
        \Hom_{\Dfd(B)}(X,Y[i])\cong\Hom_{\D^b(\Hh)}(R(X),R(Y)[i]),\quad\text{for all $i\leq 1$}.
    \end{equation}
    Let $\X(\PP)=R^{-1}(\F(\PP)[d])$ and $\Y(\PP)=R^{-1}(\T(\PP))$. Then $(\X(\PP),\Y(\PP))$ is a split $s$-torsion pair in $\emod{d}{B}$.

    Let $X,Y,Z\in\emod{d}{B}$ be indecomposable. We first claim that 
    \[\begin{array}{rl}
        (\star) & \text{if $R(X),R(Y),R(Z)\in\Hh[r]$ for some $r\in\mathbb{Z}$, then for any morphisms $g_1\colon Y\to Z[1]$} \\
         & \text{and $g_2\colon Z\to X[1]$, we have $g_2[1]\circ g_1=0$.}
    \end{array}\]
    Extend $g_2$ to a triangle:
    \[X\to W\xrightarrow{h} Z\xrightarrow{g_2} X[1].\]
    Since $\emod{d}{B}$ is closed under extensions, we have $W\in\emod{d}{B}$. Applying the functor $\Hom_{\D^b(\Hh)}(R(Y),-)$ to the image of this triangle under $\widetilde{R}$, we obtain an exact sequence
    \[\Hom_{\D^b(\Hh)}(R(Y),R(W)[1])\to\Hom_{\D^b(\Hh)}(R(Y),R(Z)[1])\to0.\]
    By \eqref{eq:isos} for $i=1$, we obtain a surjective map
    \[\Hom_{\Dfd(B)}(Y,W[1])\xrightarrow{h[1]\circ-}\Hom_{\Dfd(B)}(Y,Z[1]).\]
    Thus, the morphism $g_1$ factors through $h[1]$. Therefore, $g_2[1]\circ g_1=0$, completing the proof of the claim $(\star)$.
    
    Now fix an indecomposable object $Y\in\Y(\PP)$ and let $X$ be an indecomposable object in $\emod{d}{B}$. Suppose that there is a non-zero morphism $f\colon Y\to X[n]$ in $\Dfd(B)$ for some $n\geq1$. By Remark~\ref{rmk:twocases} and Lemma~\ref{lem:factorization}, $f$ is a sum of non-zero compositions
    \[
    f_n[n-1]\circ\cdots\circ f_2[1]\circ f_1,
    \]
    where $f_i\colon X_{i-1}\to X_i[1]$, and $X_0=Y,\ldots,X_n=X$ are indecomposable in $\emod{d}{B}$. Since $\Hh$ is hereditary, for any $0\leq i\leq n$, we have $R(X_i)\cong M_i[r_i]$ for some indecomposable $M_i\in\Hh$ and $r_i\in\mathbb{Z}$. Thus, the isomorphism in \eqref{eq:isos} for $i=1$ shows that
    \[\Hom_{\D^b(\Hh)}(M_{i-1},M_i[r_i+1-r_{i-1}])\cong\Hom_{\D^b(\Hh)}(M_{i-1}[r_{i-1}],M_i[r_i][1])\neq 0.\]
    Since $\Hh$ is hereditary, it follows that $r_{i-1}-r_i$ equals either $0$ or $1$, for any $1\leq i\leq n$. Since $R(Y)\in\T(\PP)$, we have $r_i\leq r_0\leq d-1$ for all $i$. Since the $s$-torsion pair $(\F(\PP)[d],\T(\PP))$ is split and $\F(\PP)[d]\subseteq(\extend{d}{\Hh})[d]$, it follows that all $R(X_i)$ belong to $\T(\PP)$ and hence $0\leq r_n\leq\cdots\leq r_0\leq d-1$.

    Let $V_i=X_i[r_0-r_i]$, $0\leq i\leq n$. Since $\D(\PP)^{\leq0}$ is closed under $[1]$ and $M_i[r_0]\in\extend{d}{\Hh}$, we have $\widetilde{R}(V_i)=\widetilde{R}(X_i)[r_0-r_i]\cong M_i[r_0]\in\T(\PP)$. Since $p_*$ preserves cohomology and $F(\PP)\cong\Gamma$, we have
    \[
    H^j(V_i)\cong H^j(p_*V_i)\cong\Hom_{\D^b(\Hh)}(\PP,\widetilde{R}(V_i)[j])=0\ \text{for all }j\notin[-d+1,0].
    \]
    Thus $V_i\in\emod{d}{B}$ and $R(V_i)\cong M_i[r_0]$. There are morphisms
    \[g_i:=f_i[r_0-r_{i-1}]\colon V_{i-1}\to V_i[m_i],\ 1\leq i\leq n,\] where $m_i=r_i+1-r_{i-1}\in\{0,1\}$. We claim that at most one $m_i$ equals $1$. Otherwise, choose $i<j$ such that $m_i=m_j=1$ and $m_k=0$ for all $i<k<j$. Let
    \[u=g_{j-1}\circ\cdots\circ g_{i+1}\colon V_i\to V_{j-1},\]
    where $u=1_{V_i}$ if $j=i+1$. By the claim~$(\star)$, we have $(g_j\circ u)[1]\circ g_i=0$, contradicting the non-vanishing of the chosen composition. Hence, $r_0-r_n$ equals $n$ or $n-1$. So $n\leq r_0-r_n+1\leq d$. This proves $\pd_{\emod{d}{B}}\left(\Y(\PP)\right)\leq d$. Dually, for $X\in\X(\PP)$, the same argument with $V_i=X_i[r_n-r_i]$, using that $\D(\PP)^{\geq1}$ is closed under $[-1]$, gives $\id_{\emod{d}{B}}\left(\X(\PP)\right)\leq d$.
\end{proof}

%===============================================================%
\section{Shod \texorpdfstring{$s$}{s}-torsion pairs}\label{sec:shod}
%===============================================================%

In this section we characterize quasi-$d$-tilted and $d$-tilted dg algebras in terms of $s$-torsion pairs (Theorem~\ref{main thm}). Our starting point is the split $s$-torsion pair constructed in Theorem~\ref{thm:silt-shod}.

\begin{definition}
    Let $B$ be a proper $d$-truncated connective dg algebra. An $s$-torsion pair $(\T,\F)$ in $\emod{d}{B}$ is called \emph{shod} if it is split and satisfies 
    \[\text{$\id_{\emod{d}{B}}\T\leq d$ and $\pd_{\emod{d}{B}}\F\leq d$.}\]
\end{definition}

When $d=1$ and $\Lambda$ is a finite-dimensional algebra, $s$-torsion pairs in $\emod{1}{\Lambda}=\mod\Lambda$ are precisely the usual torsion pairs. In this case, Coelho and Lanzilotta \cite{CoelhoLanzilotta} showed that $\Lambda$ is shod if and only if $\mod\Lambda$ admits a shod torsion pair.

Before using the dimension bounds, we show that the vanishing in Definition~\ref{defn:split} extends to all positive shifts.

%By Definition~\ref{defn:split} and the Krull-Schmidt property, an $s$-torsion pair $(\T,\F)$ in $\emod{d}{B}$ is split if and only if every indecomposable object belongs to either $\T$ or $\F$.

\begin{lemma}\label{lem:split-ext}
	Let $B$ be a proper $d$-truncated connective dg algebra. If $(\T,\F)$ is a split $s$-torsion pair in $\emod{d}{B}$, then 
    \[
    \Hom_{\D(B)}(\F,\T[r])=0,\quad\text{for all $r\geq 1$}.
    \]
\end{lemma}

\begin{proof}
    We use induction on $r$, where the starting case $r=1$ follows directly from the definition. Suppose the assertion holds for $r=s$, where $s$ is a positive integer. For any morphism $f\colon F\rightarrow T[s+1]$ with $F\in \F$ and $T\in \T$, by Remark~\ref{rmk:twocases} and Lemma~\ref{lem:factorization}, $f$ factors through $Z[1]$ for some $Z\in\emod{d}{B}$. Since the $s$-torsion pair $(\T,\F)$ is split, we have $Z\cong T_Z\oplus F_Z$ with $T_Z\in\T$ and $F_Z\in\F$. However, $\Hom_{\D(B)}(F,T_Z[1])=0$ and $\Hom_{\D(B)}(F_Z[1],T[s+1])\cong\Hom_{\D(B)}(F_Z,T[s])=0$ by the induction assumption. Thus, $f=0$.
\end{proof}

Recall from Section~\ref{subsec:extheart} that an $s$-torsion pair $(\T,\F)$ in $\emod{d}{B}$ induces a bounded $t$-structure $\tstr_{(\T,\F)}$ on $\Dfd(B)$ with heart $\Hh_{(\T,\F)}$ and $d$-extended heart $\F[d]*\T$. We now show that, for a shod $s$-torsion pair, this $t$-structure is hereditary precisely when the bound $2d+1$ from Lemma~\ref{lem:shod-bound} can be lowered to $2d$.

\begin{theorem}\label{thm:hereditary-realization}
    Let $B$ be a proper $d$-truncated connective dg algebra such that $\emod{d}{B}$ admits a shod $s$-torsion pair $(\T,\F)$. Then
    \[\gl (\emod{d}{B})\leq 2d+1.\]
    Moreover, the following are equivalent:
    \begin{enumerate}[(a)]
        \item $\gl (\emod{d}{B})\leq 2d$;
        \item $\Hom_{\D(B)}(\T,\F[2d+1])=0$;
        \item $\gl_{\Dfd(B)}(\F[d]*\T)\leq d$;
        \item The heart $\Hh_{(\T,\F)}$ of the induced $t$-structure $\tstr_{(\T,\F)}$ is Ext-finite and hereditary, and there exists a realization equivalence $\real\colon \D^b(\Hh_{(\T,\F)})\to\Dfd(B)$.
    \end{enumerate}
\end{theorem}

\begin{proof}
    Since $(\T,\F)$ is split, every indecomposable object in $\emod{d}{B}$ belongs to either $\T$ or $\F$. It follows from Lemma~\ref{lem:shod-bound} that $\gl (\emod{d}{B}) \leq2d+1$.

    For any $X,Y\in \emod{d}{B}$, since $(\T,\F)$ is split, there exist objects $T_X,T_Y\in \T$ and $F_X,F_Y\in \F$ such that $X\cong T_X\oplus F_X$ and $Y\cong T_Y\oplus F_Y$.
    Since $\id_{\emod{d}{B}}T_Y\leq d$ and $\pd_{\emod{d}{B}}F_X\leq d$, we have 
    \[\Hom(X,Y[2d+1])\cong\Hom(T_X,F_Y[2d+1]).\]
    Since $\gl(\emod{d}{B})\leq 2d+1$, we obtain the equivalence between $(a)$ and $(b)$.
	
	Let $q>d$. Since $\pd_{\emod{d}{B}}\F\leq d$, we have $\Hom(\F,\F[q])=0$, which implies
    \begin{equation}\label{eq:01}
        \Hom(\F[d],\F[d][q])=0.
    \end{equation}
    Since $\id_{\emod{d}{B}}\T\leq d$, we have
    \begin{equation}\label{eq:02}
    \Hom(\T,\T[q])=0.
    \end{equation}
    By Lemma~\ref{lem:split-ext}, since $q-d\geq 1$, we have
    \begin{equation}\label{eq:03}
    \Hom(\F[d],\T[q])=0.
    \end{equation}
    Combining \eqref{eq:01}, \eqref{eq:02} and \eqref{eq:03}, we obtain the equivalence
    \[\Hom(\F[d]*\T,(\F[d]*\T)[q])=0\ \Longleftrightarrow\  \Hom(\T,\F[d][q])=0.\]
    Consequently, we obtain the implications $(a)\Longrightarrow (c)\Longrightarrow (b)$.
    
    Since $\Dfd(B)$ is Hom-finite, its heart $\Hh_{(\T,\F)}$ is Ext-finite. The equivalence between $(c)$ and $(d)$ now follows from Proposition~\ref{prop:here-equiv}.
\end{proof}

We next recover $B$, up to quasi-isomorphism, as the dg endomorphism algebra of a $(d+1)$-term silting object in the bounded derived category $\D^b(\Hh_{(\T,\F)})$ of the hereditary heart $\Hh_{(\T,\F)}$.

\begin{proposition}\label{prop:siltfromBd}
    Under the equivalent conditions of Theorem~\ref{thm:hereditary-realization}, choose a realization equivalence
    \[
    \real\colon\D^b(\Hh_{(\T,\F)})\xrightarrow{\sim}\Dfd(B)
    \]
    admitting a dg lift, as in Lemma~\ref{lem:real-lift}. Then $\PP:=\real^{-1}(B[d])$ is a $(d+1)$-term silting object in $\D^b(\Hh_{(\T,\F)})$ and $\REnd_{\Hh_{(\T,\F)}}(\PP)\qis B$.
\end{proposition}

\begin{proof}
	By Lemma~\ref{lem:Dfd-per}, we have $\Dfd(B)=\per(B)$. Therefore, $B[d]$ is a silting object in $\Dfd(B)$. It follows that $\PP$ is a silting object in $\D^b(\Hh_{(\T,\F)})$. 
    
    By construction, $\Hh_{(\T,\F)}\subseteq\Dfd(B)^{[-d,0]}$.
    For each $X\in\Hh_{(\T,\F)}$, we have
    \[
        \Hom_{\D^b(\Hh_{(\T,\F)})}(\PP,X[i])
        \cong\Hom_{\Dfd(B)}(B[d],X[i])
        \cong H^{i-d}(X).
    \]
    This vanishes for $i\notin[0,d]$, so $\PP$ is $(d+1)$-term. 
    
    Finally, by Lemma~\ref{lem:real-lift}, we have $\REnd_{\Hh_{(\T,\F)}}(\PP)\qis\REnd_B(B[d])\qis B.$
\end{proof}

\begin{remark}
    The object $\PP$ of Proposition~\ref{prop:siltfromBd} is a tilting object in $\extend{d}{\Hh_{(\T,\F)}}$ if and only if $B\in\F$. Indeed, $\PP$ is silting, so by Lemma~\ref{lem:tilt-silt} it suffices to determine when $\PP$ lies in this extended heart. Since $\real(\PP)\cong B[d]$, we have
    \[
    \PP\in\extend{d}{\Hh_{(\T,\F)}}
    \iff B[d]\in\F[d]*\T
    \iff B\in\F,
    \]
    where the last equivalence follows from $B[d]\in\Dfd(B)^{\leq-d}$ and $(\F[d]*\T)\cap\Dfd(B)^{\leq-d}=\F[d]$ by canonical truncation. For example, when $B=\k$, the shod pair $(\emod{d}{\k},0)$ induces the canonical $t$-structure, and $\PP\cong\k[d]\notin\emod{d}{\k}$.
\end{remark}

Proposition~\ref{prop:compression} allows us to change the hereditary heart if necessary. To treat the $d$-tilted case, we now determine when $\Hh_{(\T,\F)}$ itself is equivalent to the module category of a finite-dimensional hereditary algebra.

For a proper $d$-truncated connective dg algebra $B$, a silting object $\QQ$ in $\per(B)$ is called \emph{$(d+1)$-term} if $\QQ\in\add B*\add B[1]*\cdots*\add B[d]$, and \emph{tilting} if $\Hom_{\per(B)}(\QQ,\QQ[i])=0$ for all $i<0$.

%For such an object, we define 

%We say that $\QQ$ \emph{induces} $(\T,\F)$ if $(\T,\F)=(\T(\QQ),\F(\QQ))$. Recall that $\QQ$ 

\begin{proposition}\label{prop:ff}
	Let $B$ be a proper $d$-truncated connective dg algebra. Assume that $\gl (\emod{d}{B})\leq 2d$ and $\emod{d}{B}$ admits a shod $s$-torsion pair $(\T,\F)$. Then the following are equivalent:
	\begin{enumerate}[(a)]
		\item $(\T,\F)$ is functorially finite;
		\item The heart $\Hh_{(\T,\F)}$ of the $t$-structure $\tstr_{(\T,\F)}$ is equivalent to $\mod H$ for a finite-dimensional hereditary algebra $H$;
		\item There exists a $(d+1)$-term tilting object $\QQ\in\per(B)$ such that
        \[\T=\{X\in \emod{d}{B}\mid\Hom_{\D(B)}(\QQ,X[i])=0\  \text{for all $i>0$}\},\]
        \[\F=\{X\in \emod{d}{B}\mid\Hom_{\D(B)}(\QQ,X[i])=0\ \text{for all $i\leq 0$}\}.\]
	\end{enumerate}
\end{proposition}

\begin{proof}
    By Theorem~\ref{thm:hereditary-realization}, the abelian category $\Hh_{(\T,\F)}$ is hereditary and there exists a realization equivalence $\real\colon\D^b(\Hh_{(\T,\F)})\xrightarrow{\sim}\Dfd(B)$.
    
    Replacing $B$ by $\sigma^{\leq0}B$ if necessary, we may assume that $B$ is non-positive. Note that, by \cite[Corollary 1.10]{Zhou}, $\Hom_{\D(B)}(\T,\F[-j])=0$ for all $j\geq1$. Therefore, by \cite[Corollary~4.1]{HuangZhang} and its dual, condition~$(a)$ is equivalent to the existence of a $(d+1)$-term silting object $\QQ\in\per(B)$ satisfying the two equalities in $(c)$.

    By \cite[Theorem~3.3]{Zhanghoujun} and  \cite[Lemma~3.6]{AdachiMizunoYang}, there exists a bijection between the isomorphism classes of basic $(d+1)$-term silting objects in $\per(B)$ and the algebraic $t$-structures $(\C^{\leq0},\C^{\geq0})$ on $\Dfd(B)$ satisfying
    $\Dfd(B)^{\leq-d}\subseteq\C^{\leq0}\subseteq\Dfd(B)^{\leq0}$.
    Let $(\D(\QQ)^{\leq0},\D(\QQ)^{\geq0})$ be the $t$-structure
    associated with a $(d+1)$-term silting object $\QQ\in\per(B)$.
    By definition, we have
    \begin{align*}
        \D(\QQ)^{\leq0}\cap\emod{d}{B}
        &=\{X\in\emod{d}{B}\mid
        \Hom_{\D(B)}(\QQ,X[i])=0
        \ \text{for all }i>0\},\\
        \D(\QQ)^{\geq1}\cap\emod{d}{B}
        &=\{X\in\emod{d}{B}\mid
        \Hom_{\D(B)}(\QQ,X[i])=0
        \ \text{for all }i\leq0\}.
    \end{align*}
    Hence, by \cite[Proposition~1.9]{Zhou}, $\QQ$ satisfies the two
    equalities in \textup{(c)} if and only if
    \[
        (\D(\QQ)^{\leq0},\D(\QQ)^{\geq0})
        =\tstr_{(\T,\F)}.
    \]
    Thus condition~\textup{(a)} is equivalent to
    $\tstr_{(\T,\F)}$ being algebraic.

    If $(a)$ holds, then for such a silting object $\QQ$,
    we have
    $\Hh_{(\T,\F)}\simeq\mod\End_{\D(B)}(\QQ)$
    by \cite[Proposition~4.6]{AdachiMizunoYang}.
    Since $\Hh_{(\T,\F)}$ is hereditary, so is
    $\End_{\D(B)}(\QQ)$. Thus $(b)$ holds.
    Conversely, if $(b)$ holds, then $\tstr_{(\T,\F)}$
    is algebraic, and hence $(a)$ holds.

    It remains to show that any $(d+1)$-term silting object $\QQ$
    satisfying the two equalities in \textup{(c)} is tilting.
    Since $B$ is proper, $\QQ\in\Dfd(B)$.
    Since $\Hh_{(\T,\F)}$ is hereditary, by the realization equivalence $\real$, we have $\QQ\cong\bigoplus_{r\in\mathbb Z}M_r[r]$, with $M_r\in\Hh_{(\T,\F)}$. Since $\Hh_{(\T,\F)}=\D(\QQ)^{\leq0}\cap\D(\QQ)^{\geq0}$, we have $\Hom_{\Dfd(B)}(\QQ,M[i])=0$ for all $M\in\Hh_{(\T,\F)}$ and $i\neq0$. Thus, if $M_r\neq0$, the non-zero projection $\QQ\to M_r[r]$ implies that $r=0$. Consequently, $\QQ\in\Hh_{(\T,\F)}$, and hence $\Hom_{\per(B)}(\QQ,\QQ[i])=0$ for all $i<0$. Therefore, $\QQ$ is tilting in $\per(B)$, completing the proof.
\end{proof}

We can now prove the first main result.

\begin{theorem}\label{main thm}
	Let $B$ be a proper connective dg algebra.
	\begin{enumerate}
		\item[(1)] The algebra $B$ is quasi-$d$-tilted if and only if $B$ is $d$-truncated, $\gl (\emod{d}{B}) \leq 2d$ and $\emod{d}{B}$ admits a shod $s$-torsion pair.
        \item[(2)] The algebra $B$ is $d$-tilted if and only if $B$ is $d$-truncated, $\gl (\emod{d}{B}) \leq 2d$ and $\emod{d}{B}$ admits a functorially finite shod $s$-torsion pair.
	\end{enumerate}
\end{theorem}

\begin{proof}
    Suppose first that $B$ is $d$-truncated and that $\emod{d}{B}$ has global dimension at most $2d$ and admits a shod $s$-torsion pair $(\T,\F)$. By Theorem~\ref{thm:hereditary-realization} and Proposition~\ref{prop:siltfromBd}, the heart $\Hh_{(\T,\F)}$ is Ext-finite and hereditary, and there exists a $(d+1)$-term silting object $\PP\in\D^b(\Hh_{(\T,\F)})$ such that $\REnd_{\Hh_{(\T,\F)}}(\PP)\qis B$. Since $B$ is $d$-truncated, by Corollary~\ref{cor:silt-trun}, $B$ is quasi-$d$-tilted. If $(\T,\F)$ is functorially finite, then $\Hh_{(\T,\F)}\simeq\mod A$ for some finite-dimensional hereditary algebra $A$ by Proposition~\ref{prop:ff}. Thus $B$ is $d$-tilted by the last assertion of Corollary~\ref{cor:silt-trun}.

    Conversely, suppose that $B\qis\REnd_{\Hh}(\PP)$ for an Ext-finite hereditary abelian category $\Hh$ and a tilting object $\PP$ in $\extend{d}{\Hh}$. By Lemma~\ref{lem:tilt-silt} and
Remark~\ref{rmk:term}(2),
$\PP$ is a $(d+1)$-term silting object in $\D^b(\Hh)$.
Hence $B$ is $d$-truncated by
Corollary~\ref{cor:silt-trun}. 

Let $\Gamma=\sigma^{\leq0}\REnd_{\Hh}(\PP)$. Since $\PP$ is silting, $\Gamma\qis\REnd_{\Hh}(\PP)\qis B$. As $B$ is $d$-truncated, the canonical projection $\Gamma\to\eend{d}{}(\PP)$ is a quasi-isomorphism. Thus, the functor $\widetilde R$ in the proof of Theorem~\ref{thm:silt-shod} is a triangle equivalence. Composing its quasi-inverse with the equivalence $\Dfd(\eend{d}{}(\PP))\simeq\Dfd(B)$ induced by the quasi-isomorphisms above, we obtain a triangle equivalence
$$G\colon\D^b(\Hh)\xrightarrow{\sim}\Dfd(B).$$
By Theorem~\ref{thm:silt-shod}, $G$ takes $(\F(\PP)[d],\T(\PP))$ to a shod $s$-torsion pair $(\X(\PP),\Y(\PP))$ in $\emod{d}{B}$. The former pair induces the shifted canonical $t$-structure $(\D^b(\Hh)^{\leq-d},\D^b(\Hh)^{\geq-d})$ on $\D^b(\Hh)$ by \cite[Proposition~3.19(2)]{GuZh}. Thus $G\circ[d]$ identifies the canonical $t$-structure on $\D^b(\Hh)$ with the $t$-structure on $\Dfd(B)$ induced by $(\X(\PP),\Y(\PP))$. In particular, the latter $t$-structure is hereditary and has heart $G(\Hh[d])$. By Lemma~\ref{lem:extend-gl}, its $d$-extended heart has global dimension at most $d$ in $\Dfd(B)$. Thus, by the implication $(c)\Longrightarrow(a)$ in Theorem~\ref{thm:hereditary-realization}, we have $\gl(\emod{d}{B})\leq2d$. 

Finally, if $B$ is $d$-tilted, we may take $\Hh=\mod A$ for a finite-dimensional hereditary algebra $A$. Then there exists an exact equivalence $G(\Hh[d])\simeq\mod A$, which implies that the shod $s$-torsion pair $(\X(\PP),\Y(\PP))$ is functorially finite by Proposition~\ref{prop:ff}.
\end{proof}

We conclude this section by considering a finite-dimensional
algebra $\Lambda$. Let $\Hh$ be an Ext-finite hereditary abelian category. By Lemma~\ref{lem:tilt-silt}, a tilting object $T$ in $\extend{d}{\Hh}$ is silting in $\D^b(\Hh)$. It is tilting in $\D^b(\Hh)$ precisely when $\REnd_{\Hh}(T)$ has cohomology concentrated in degree zero, in which case $\REnd_{\Hh}(T)\qis\End_{\D^b(\Hh)}(T)$. Thus $\Lambda$ is quasi-$d$-tilted if and only if $\Lambda\cong\End_{\D^b(\Hh)}(T)$ for some such $\Hh$ and some tilting object $T$ of $\D^b(\Hh)$ lying in $\extend{d}{\Hh}$. The algebra $\Lambda$ is $d$-tilted precisely when $\Hh$ can be chosen to be $\mod H$ for a finite-dimensional hereditary algebra $H$.

Since $\Lambda$ is $d$-truncated and
$\gl(\emod{d}{\Lambda})=\gl\Lambda+d-1$ by
Lemma~\ref{lem:extend-gl}, Theorem~\ref{main thm} gives the
following corollary.
    
\begin{corollary}
    Let $\Lambda$ be a finite-dimensional algebra.
    \begin{enumerate}[(1)]
        \item The algebra $\Lambda$ is quasi-$d$-tilted if and only if $\gl\Lambda\leq d+1$ and $\emod{d}{\Lambda}$ admits a shod $s$-torsion pair.
        \item The algebra $\Lambda$ is $d$-tilted if and only if $\gl\Lambda\leq d+1$ and $\emod{d}{\Lambda}$ admits a functorially finite shod $s$-torsion pair.
    \end{enumerate}
\end{corollary}

For $d=1$, the characterization of shod algebras by Coelho and Lanzilotta \cite{CoelhoLanzilotta} shows that part~$(1)$ recovers the homological characterization of quasi-tilted algebras due to Happel, Reiten and Smal{\o} \cite[Chapter~II, Lemma~2.1 and Theorem~2.3]{HappelReitenSmalo}.

%===============================================================%
\section{Piecewise hereditary dg algebras}\label{sec:piecewise-hereditary}
%===============================================================%

Throughout this section, let $B$ be a proper connective dg algebra. We first characterize the dg algebras that are quasi-$d$-tilted for some $d\geq1$. We then determine all such $d$ in terms of the cohomology and the strong global dimension of $B$. Finally, we discuss when the hereditary category can be chosen to be a module category and how this affects the least possible value of $d$.

For integers $a\leq b$, we set
\[
B^{[a,b]}:=\add B[a]*\add B[a+1]*\cdots*\add B[b].
\]
By \cite[Lemma~2.22(a) and Proposition~2.23(a)]{AI12}, these subcategories are closed under direct summands and
\[
\per(B)=\bigcup_{a\leq b}B^{[a,b]}.
\]

\begin{definition}\label{def:sgldim}
For $0\ne X\in\per(B)$, its \emph{$B$-length} is
\[
\ell_B(X):=\min\{b-a\mid a\leq b,\ X\in B^{[a,b]}\}.
\]
Following \cite{CL19}, we define the \emph{strong global dimension} of $B$ by
\[
\sgldim B:=\sup\{\ell_B(X)\mid X\in\ind\per(B)\},
\]
where $\ind\per(B)$ denotes the isomorphism classes of non-zero indecomposable objects. 
\end{definition}

For finite-dimensional algebras, this recovers the classical strong global dimension; see \cite[Remark~2.7]{CL19}. The following lemma computes the two endpoints of the shortest interval in the definition of $\ell_B(X)$.

\begin{lemma}[{\cite[Lemmas~2.3 and~2.8]{CL19}}]\label{lem:B-length}
For any $0\neq X\in\per(B)$, define
\[a_B(X)=\inf\{r\in\mathbb{Z}\mid\Hom_{\D(B)}(B[r],X)\ne0\},\]
\[b_B(X)=\sup\{r\in\mathbb{Z}\mid\Hom_{\D(B)}(X,B[r])\ne0\}.\]
Then both $a_B(X)$ and $b_B(X)$ are finite integers, $X\in B^{[a_B(X),b_B(X)]}$ and $\ell_B(X)=b_B(X)-a_B(X)$.
\end{lemma}

Happel and Zacharia \cite[Theorem~3.2]{HZ08} showed that a finite-dimensional algebra is piecewise hereditary if and only if it has finite strong global dimension. The following theorem extends this characterization to proper connective dg algebras and shows that the piecewise hereditary dg algebras are precisely those that are quasi-$d$-tilted for some $d\geq1$.

\begin{theorem}\label{thm:sgldim-hereditary}
Let $B$ be a proper connective dg algebra. The following are equivalent:
\begin{enumerate}[(a)]
\item $\sgldim B<\infty$;
\item there exists a triangle equivalence $\per(B)\simeq \D^b(\Hh)$ for an Ext-finite hereditary abelian category $\Hh$;
\item $B$ is piecewise hereditary;
\item $B$ is dg Morita equivalent to a finite-dimensional quasi-tilted algebra;
\item $B$ is quasi-$d$-tilted for some $d\geq1$;
\item there exist an Ext-finite hereditary abelian category $\Hh$ and a silting object $\PP\in\D^b(\Hh)$ such that $B\qis\REnd_{\Hh}(\PP)$.
\end{enumerate}
If these conditions hold, then $\per(B)=\Dfd(B)$.
\end{theorem}

\begin{proof}
The category $\per(B)$ is a Hom-finite Krull-Schmidt algebraic triangulated category with silting object $B$. Thus the equivalence $(a)\Longleftrightarrow(b)$ follows from \cite[Theorem~1.1]{CL19} and \cite[Theorem~3.3]{CR}.

$(c)\Longrightarrow(b)$: Let $F\colon\Dfd(B)\to \D^b(\Hh)$ be a triangle equivalence. Let $\huaC=F(\per(B))$. Since $\Hh$ is hereditary, every $X\in\huaC$ satisfies
\[
X\cong\bigoplus_i H^i(X)[-i].
\]
Thus each canonical truncation of $X$ is isomorphic to a direct summand of $X$, and hence belongs to $\huaC$, since $\huaC$ is thick. Hence the canonical $t$-structure on $\D^b(\Hh)$ restricts to a hereditary $t$-structure on $\huaC$ with heart $\huaC\cap\Hh$. By Lemma~\ref{lem:hereditary-real}, we obtain triangle equivalences $\per(B)\simeq\huaC\simeq\D^b(\huaC\cap\Hh)$. 

$(b)\Longrightarrow(d)$: Let $F\colon\per(B)\xrightarrow{\sim}\D^b(\Hh)$ be a triangle equivalence. Since $F(B)$ is silting, by Proposition~\ref{prop:tilt-exist}, there exists a tilting object $T_0\in\Hh$. Then $A:=\End_{\Hh}(T_0)$ is a finite-dimensional
quasi-tilted algebra.
By Lemma~\ref{lem:tilt-silt} for $d=1$, $T_0$ is a tilting
object in $\D^b(\Hh)$.
Thus $\PP:=F^{-1}(T_0)$ is a tilting object in $\per(B)$. The canonical dg algebra morphisms
\[
\REnd_B(\PP)\leftarrow \sigma^{\leq 0}\REnd_B(\PP)\rightarrow H^0\REnd_B(\PP)\cong A
\]
are quasi-isomorphisms. Since $\thick(\PP)=\per(B)$, it follows by definition that $B$ and $A$ are dg Morita equivalent.

$(d)\Longrightarrow(c)$: Let $A$ be a finite-dimensional quasi-tilted algebra dg Morita equivalent to $B$. The induced triangle equivalence $\D(B)\simeq\D(A)$ restricts to triangle equivalences $\per(B)\simeq\per(A)$ and $\Dfd(B)\simeq\Dfd(A)$. By \cite[Chapter~II, Proposition~2.2]{HappelReitenSmalo},
we have $\gl A\leq2$. Hence $\per(A)=\Dfd(A)\simeq\D^b(\mod A)$.
It follows that $\per(B)=\Dfd(B)$ and $\Dfd(B)\simeq\D^b(\mod A)$. Since $A$ is quasi-tilted, by \cite[Chapter~I, Theorem~4.6]{HappelReitenSmalo}, $\D^b(\mod A)$ is triangle equivalent to the bounded derived category of an Ext-finite hereditary abelian category.

$(b)\Longrightarrow(f)$: Let $F\colon\per(B)\xrightarrow{\sim}\D^b(\Hh)$ be a triangle equivalence. The canonical $t$-structure on $\D^b(\Hh)$ induces a hereditary $t$-structure on $\per(B)$ with heart $\Hh':=F^{-1}(\Hh)$. By Lemmas~\ref{lem:hereditary-real} and~\ref{lem:real-lift}, there exists a realization equivalence $\real\colon\D^b(\Hh')\xrightarrow{\sim}\per(B)$ admitting a dg lift. The object $\PP:=\real^{-1}(B)$ is silting in $\D^b(\Hh')$ and satisfies
\[
\REnd_{\Hh'}(\PP)\qis\REnd_B(B)\qis B.
\]

$(f)\Longrightarrow(e)$: Let $\PP$ be a silting object in $\D^b(\Hh)$ such that $B\qis\REnd_{\Hh}(\PP)$. There exist integers $a\leq b$ such that $\PP\in\D^b(\Hh)^{[a,b]}$. Let $d=b-a+1$. Then $T:=\PP[b]$ is a silting object in $\D^b(\Hh)$ lying in $\D^b(\Hh)^{[a-b,0]}=\extend{d}{\Hh}$. Thus, by Lemma~\ref{lem:tilt-silt}, $T$ is a tilting object
in $\extend{d}{\Hh}$.
Since $\REnd_{\Hh}(T)\qis\REnd_{\Hh}(\PP)\qis B$,
we conclude that $B$ is quasi-$d$-tilted.

$(e)\Longrightarrow(b)$: By definition, $B\qis\REnd_{\Hh}(T)$ for an Ext-finite hereditary abelian category $\Hh$ and a tilting object $T\in\extend{d}{\Hh}$. By Lemma~\ref{lem:tilt-silt}, $\thick(T)=\D^b(\Hh)$. By \cite[Theorem~3.8(b)]{KellerDG}, there exists a triangle equivalence $\D^b(\Hh)\simeq\per\bigl(\REnd_{\Hh}(T)\bigr)$. Since quasi-isomorphic dg algebras have equivalent perfect derived categories, we obtain a triangle equivalence $\per(B)\simeq\D^b(\Hh)$, proving $(b)$.
\end{proof}

We next compare strong global dimension with the global dimension of the extended module category considered in Section~\ref{sec:shod}.

\begin{corollary}\label{cor:strong-global-bound}
Let $B$ be a proper connective dg algebra. For any $d\geq1$, we have
\[\gl(\emod{d}{B})\leq\sgldim B+d-1.\]
\end{corollary}

\begin{proof}
It suffices to consider $\sgldim B<\infty$. By Theorem~\ref{thm:sgldim-hereditary}, $\per(B)=\Dfd(B)$. By Lemma~\ref{lem:extend-gl}, it suffices to prove the required inequality for $d=1$. 

For any $N\in\emod{1}{B}$, since $\Hom_{\D(B)}(B,N[i])=0$ for all $i>0$, we have 
\[\gl\left(B^{[0,j]}\cap\emod{1}{B}\right)\leq j,\quad\text{for all $j\geq 0$.}\]
For any $M\in\ind(\emod{1}{B})$, we have $a_B(M)=0$. So by Lemma~\ref{lem:B-length}, we have $M\in B^{[0,\ell_B(M)]}\subseteq B^{[0,\sgldim B]}$, which implies $\emod{1}{B}\subseteq B^{[0,\sgldim B]}$. Therefore, we obtain $\gl(\emod{1}{B})\leq\sgldim B$.
\end{proof}

We now fix $d\geq1$ and study which piecewise hereditary dg algebras are quasi-$d$-tilted. This leads to a higher analogue of the characterization of quasi-tilted algebras in terms of strong global dimension due to Happel and Zacharia \cite[Proposition~3.3]{HZ08}. For a related result in the case of finite-dimensional algebras over an algebraically closed field, see \cite[Theorem~1]{ALM17}.

\begin{theorem}\label{thm:quasi-sgldim}
Let $B$ be a proper $d$-truncated connective dg algebra.
Then $B$ is quasi-$d$-tilted if and only if $\sgldim B\leq d+1$.
\end{theorem}

\begin{proof}
Suppose first that $B\qis\REnd_{\Hh}(T)$, where $\Hh$ is an Ext-finite and hereditary abelian category and $T$ is a tilting object in $\extend{d}{\Hh}$. By Lemma~\ref{lem:tilt-silt}, $\thick(T)=\D^b(\Hh)$. Then by \cite[Theorem~3.8(b)]{KellerDG}, there exists a triangle equivalence
\[
F\colon\per(B)\xrightarrow{\sim}\D^b(\Hh),
\]
with $F(B)\cong T$. Since
\[
T\in\extend{d}{\Hh}=\add\!\left(\bigcup_{i=0}^{d-1}\Hh[i]\right),
\]
the estimate in the proof of \cite[Theorem~1.1]{CL19} (pp.~5233--5234, with $r=d-1$) gives $\sgldim B\leq d+1$.
%This is the silting version of the estimate used in \cite[Proposition~3.1]{HZ08}.

Conversely, suppose that $\sgldim B\leq d+1$, and write $B=\bigoplus_{i=1}^n B_i$ with each $B_i$ indecomposable. We use paths as in \cite[Section~2]{HZ08}. A \emph{path} of length $m$ in $\per(B)$ is a sequence of indecomposable objects $X_0,\ldots,X_m$ such that, for each $0\leq i<m$, either $\Hom_{\D(B)}(X_i,X_{i+1})\neq 0$ or $X_{i+1}\cong X_i[1]$. It is a \emph{strong path} if $\Hom_{\D(B)}(X_i,X_{i+1})\neq 0$ for every $i$. We write $X\rightsquigarrow Y$ if there is a path from $X$ to $Y$, allowing paths of length zero.

We claim that there is no path from $B_i[d]$ to $B_j$ for any
$i,j$. Suppose otherwise. Moving all shift steps to the beginning gives a strong path $B_i[d+s]\rightsquigarrow B_j$ for some $s\geq 0$. Indeed, a non-zero morphism $A\to C$ followed by the shift step $C\rightsquigarrow C[1]$ can be replaced by $A\rightsquigarrow A[1]\to C[1]$. Since $H^{-d-s}(B)=0$, this strong path has length at least two. By \cite[Theorem~2.5]{HZ08}, there exist $t\geq s$, an indecomposable object $X$, and a strong path
\[
B_i[d+t]\xrightarrow{\ f\ }X\xrightarrow{\ g\ }B_j.
\]
Since $\Hom_{\D(B)}(B[d+t],B)\cong H^{-d-t}(B)=0$, we have $g\circ f=0$. In particular, $f$ is not an isomorphism. Complete $f$ to a triangle
\[
B_i[d+t]\xrightarrow{f}X\xrightarrow{u}\bigoplus_{\nu=1}^r Z_{\nu}\xrightarrow{v}B_i[d+t+1],
\]
with each $Z_{\nu}$ indecomposable. By \cite[Lemma~1.2(ii)]{HZ08}, every component $v_{\nu}\colon Z_{\nu}\to B_i[d+t+1]$ is non-zero. Since $g\circ f=0$, there exists a morphism $h\colon\bigoplus_{\nu=1}^r Z_{\nu}\to B_j$ such that $g=h\circ u$. Since $g\neq 0$, we have $h\neq 0$. Hence, there exists a non-zero component $h_{\nu}\colon Z_{\nu}\to B_j$. It is not an isomorphism, because $v_{\nu}\neq 0$ and $\Hom_{\D(B)}(B,B[d+t+1])\cong H^{d+t+1}(B)=0$. Complete $h_{\nu}$ to a triangle
\begin{equation}\label{eq:hnu}
    B_j[-1]\xrightarrow{q}E\xrightarrow{p}Z_{\nu}\xrightarrow{h_{\nu}}B_j.
\end{equation}
Note that we have $v_{\nu}\circ p\neq 0$. Indeed, if $v_{\nu}\circ p=0$, then the non-zero morphism $v_{\nu}$ factors through $h_{\nu}$. However, $\Hom(B_j,B_i[d+t+1])=0$, a contradiction. Then there exists an indecomposable direct summand $Y$ of $E$ on which $v_{\nu}\circ p$ is non-zero. Applying \cite[Lemma~1.2(ii)]{HZ08} to the triangle~\eqref{eq:hnu}, we see that the component of $q$ with target $Y$ is non-zero. Hence, we have $\Hom_{\D(B)}(B_j[-1],Y)\neq0$ and $\Hom_{\D(B)}(Y,B_i[d+t+1])\neq0$. By Lemma~\ref{lem:B-length},
\[
\ell_B(Y)=b_B(Y)-a_B(Y)
\geq(d+t+1)-(-1)=d+t+2>d+1,
\]
a contradiction. This proves the claim.

Following the construction in the proof of $(3)\Longrightarrow(1)$ of \cite[Theorem~5.1]{CR}, let $\U$ be the additive subcategory of $\per(B)$ generated by the indecomposable objects reachable by a path from some $B_i$, and let $\V$ be generated by the remaining indecomposable objects. Then we have $\Hom_{\D(B)}(\U,\V)=0$, $\U[1]\subseteq\U$ and $\V[-1]\subseteq\V$. Moreover, every object of $\per(B)$ is isomorphic to $U\oplus V$ for some $U\in\U$ and $V\in\V$. Thus $\tstr:=(\U,\V[1])$ is a split $t$-structure with heart $\Hh:=\U\cap\V[1]$.

If there were a path from $B_j$ to $B_i[-d]$ for some $1\leq i,j\leq n$, shifting it by $[d]$ would give a path from $B_j[d]$ to $B_i$, contradicting the claim. Hence $B[-d]\in\V$, and therefore $B\in\U\cap\V[d]$. Since $\per(B)=\thick(B)$, it follows that the $t$-structure $\tstr$ is bounded. Since $\tstr$ is split and bounded, it is hereditary by \cite[Lemma~3.1]{Hubery}. By Lemma~\ref{lem:hereditary-real} and Lemma~\ref{lem:real-lift}, there exists a realization equivalence
\[
\real\colon\D^b(\Hh)\xrightarrow{\sim}\per(B)
\]
admitting a dg lift such that $\REnd_{\Hh}(T)\qis\huaEnd_{C_{\mathrm{dg}}(B)}(B)\qis B$, where $T:=\real^{-1}(B)$. Since $B\in\U\cap\V[d]$ and $B$ is silting in $\per(B)$, by Lemma~\ref{lem:tilt-silt}, the object $T$ is a tilting object in $\extend{d}{\Hh}$. Moreover, $\Hh$ is Ext-finite since $\per(B)$ is Hom-finite. Thus $B$ is quasi-$d$-tilted.
\end{proof}

Note that for a proper connective dg algebra $B$, if $\sgldim B\leq d+1$, then $H^{-j}(B)=\Hom_{\per(B)}(B,B[-j])=0$ for all $j\geq d+1$ by \cite[Lemma~3.2(1) and Proposition~3.3]{CL19}. Hence, $B$ is $(d+1)$-truncated. Thus, by Theorem~\ref{thm:quasi-sgldim}, we have
\[B\text{ is quasi-}d\text{-tilted}\Longleftrightarrow
\sgldim B\leq d+1
\text{ and }H^{-d}(B)=0.
\]

The $d$-truncatedness of $B$ and the inequality $\sgldim B\leq d+1$ give two lower bounds on $d$ for $B$ to be quasi-$d$-tilted. If $B$ is piecewise hereditary, the larger of these two bounds is attained.

\begin{corollary}\label{cor:bounds}
    Let $B$ be a piecewise hereditary proper connective dg algebra. Then
    \[\min\{d\geq1\mid B\text{ is quasi-$d$-tilted}\}=\max\bigl\{1-\inf\{i\mid H^i(B)\ne0\},\ \sgldim B-1\bigr\}.\]
\end{corollary}

\begin{proof}
    By Theorem~\ref{main thm}, every quasi-$d$-tilted dg algebra is $d$-truncated. Therefore, by Theorem~\ref{thm:quasi-sgldim}, a piecewise hereditary proper connective dg algebra $B$ is quasi-$d$-tilted if and only if both $\inf\{i\mid H^i(B)\ne0\}\geq -d+1$ and $\sgldim B\leq d+1$. Thus, we obtain the required equality.
\end{proof}

We can now relate the two characterizations of quasi-$d$-tilted dg algebras. By Corollary~\ref{cor:strong-global-bound}, the bound $\sgldim B\leq d+1$ implies the bound $\gl(\emod{d}{B})\leq2d$ in Theorem~\ref{main thm}. The following is immediate from Theorems~\ref{main thm} and~\ref{thm:quasi-sgldim}.

\begin{corollary}\label{cor:sgldim-shod}
    Let $B$ be a proper $d$-truncated connective dg algebra. Then $\sgldim B\leq d+1$ if and only if $\gl(\emod{d}{B})\leq2d$ and $\emod{d}{B}$ admits a shod $s$-torsion pair.
\end{corollary}

We now study when a quasi-$d$-tilted dg algebra is $m$-tilted for some $m\geq1$. The following condition is clearly necessary.

\begin{definition}
    We say that a piecewise hereditary dg algebra $B$ is \emph{of hereditary algebra type} if there exists a triangle equivalence $\Dfd(B)\simeq\D^b(\mod H)$ for a finite-dimensional hereditary algebra $H$.    
\end{definition}

We will show that under this condition one can take $m=d+1$. To control the cohomological degrees under the change of category, we first choose a tilting object with hereditary endomorphism algebra in the original heart.

\begin{lemma}\label{lem:tilting}
    Let $\Hh$ be an Ext-finite hereditary abelian category. If there exists a triangle equivalence $\D^b(\Hh)\simeq\D^b(\mod H)$ for a finite-dimensional hereditary algebra $H$, then $\Hh$ contains a tilting object whose endomorphism algebra is hereditary.
\end{lemma}

\begin{proof}
    Let $F\colon\D^b(\mod H)\simeq\D^b(\Hh)$ be a triangle equivalence. Since $F(H)$ is silting, $\Hh$ admits a tilting object by Proposition~\ref{prop:tilt-exist}. Without loss of generality, we assume that $\Hh$, and hence $H$, is connected. 
    
    If $\Hh$ contains a non-zero projective object, by \cite[Theorem~4.2]{Happelquasi}, $\Hh$ is equivalent to the category of finitely generated modules over some finite-dimensional hereditary algebra, and we are done. 
    
    If $\Hh$ contains no non-zero projective objects, we claim that $F(H)[-r]\in\Hh$ for some integer $r$, which completes the proof. To show the claim, first note that by \cite[Proposition~I.4.8]{HappelReitenSmalo} and its proof, $\D^b(\Hh)$ has Auslander-Reiten triangles, and any Auslander-Reiten triangle $X\to Y\to Z\to X[1]$ with $Z\in\Hh$ gives rise to an Auslander-Reiten sequence $X\to Y\to Z$ in $\Hh$. Thus, any irreducible morphism between indecomposable objects in $\D^b(\Hh)$ lies in some $\Hh[r]$. Second, the indecomposable projective $H$-modules form a connected full subquiver of the Auslander-Reiten quiver of $\mod H$ (cf.~\cite[Section~1.6]{HaRi}). The corresponding irreducible morphisms remain irreducible in $\D^b(\mod H)$. Thus, the images of indecomposable summands of $H$ under $F$ lie in the same $\Hh[r]$. Thus $F(H)[-r]$ is tilting in $\Hh$ by Lemma~\ref{lem:tilt-silt} for $d=1$, and its endomorphism algebra is isomorphic to $H$.
\end{proof}

\begin{proposition}\label{prop:one-extra-layer}
    Any quasi-$d$-tilted dg algebra of hereditary algebra type is $(d+1)$-tilted.
\end{proposition}

\begin{proof}
    Write $B\qis\REnd_{\Hh}(T)$, where $\Hh$ is an Ext-finite hereditary abelian category and $T$ is a tilting object in $\extend{d}{\Hh}$. By Lemma~\ref{lem:tilt-silt}, $T$ is a silting object in $\D^b(\Hh)$. By \cite[Theorem~3.8(b)]{KellerDG} and Theorem~\ref{thm:sgldim-hereditary}, we have
    \[\D^b(\Hh)\simeq\per(B)=\Dfd(B)\simeq\D^b(\mod H).\]
    By Lemma~\ref{lem:tilting}, there exists a tilting object $T_0\in\Hh$ such that $H_0:=\End_{\Hh}(T_0)$ is hereditary. By \cite[Theorem~3.8(b) and Section~4.6]{KellerDG}, there exists a triangle equivalence
    \[F=\RHom_{\Hh}(T_0,-)\colon\D^b(\Hh)\xrightarrow{\sim}\D^b(\mod H_0)\]
    admitting a dg lift. For any $X\in\Hh$, we have
    \[H^j(F(X))\cong\Hom_{\D^b(\mod H_0)}(H_0,F(X)[j])\cong\Hom_{\D^b(\Hh)}(T_0,X[j])=0,\ \text{for all $j\notin\{0,1\}$.}\]
    Since $T$ is a tilting object in $\extend{d}{\Hh}$, it follows that $\PP:=F(T)[1]$ is silting in $\D^b(\mod H_0)$ and lies in $\emod{(d+1)}{H_0}$. Thus, by Lemma~\ref{lem:tilt-silt}, $\PP$ is a tilting object in $\emod{(d+1)}{H_0}$. By Lemma~\ref{lem:dg-morita}, we have
    \[\REnd_{\mod H_0}(\PP)\qis\REnd_{\Hh}(T)\qis B.\]
    Thus $B$ is $(d+1)$-tilted.
\end{proof}

It follows from Theorem~\ref{thm:sgldim-hereditary} and Proposition~\ref{prop:one-extra-layer} that $B$ is of hereditary algebra type if and only if it is $m$-tilted for some $m\geq1$. In this case, if $d$ is the least integer for which $B$ is quasi-$d$-tilted, then the least $m$ for which $B$ is $m$-tilted is either $d$ or $d+1$.

In the following examples, we assume that the field $\k$ is algebraically closed. The first example shows that the additional layer in Proposition~\ref{prop:one-extra-layer} is necessary even for $d=1$. The second example shows that a piecewise hereditary proper connective dg algebra need not be of hereditary algebra type. The third example shows that a piecewise hereditary proper connective dg algebra may not be formal.

\begin{example}\label{ex:extra-layer}
    Let $\Lambda=\k Q/(\lambda\alpha,\delta\mu)$ be a finite-dimensional algebra, where $Q$ is
    \[
    \begin{tikzcd}[column sep=large]
    1\arrow[r,"\delta"]&2\arrow[r,shift left=.7ex,"\lambda"]\arrow[r,shift right=.7ex,"\mu"']&3\arrow[r,"\alpha"]&4.
    \end{tikzcd}
    \]
    By \cite[Section~3]{ASS17}, $\Lambda$ is quasi-1-tilted but not 1-tilted. We realize $\Lambda$, up to quasi-isomorphism, as the dg endomorphism algebra of a tilting object in $2\text{-}\mod H$, where $H=\k Q_H$ with $Q_H$ given by
    \[
    \begin{tikzcd}[column sep=large,row sep=small]
    &2\arrow[dr,"b"]&\\
    1\arrow[ur,"a"]\arrow[dr,"c"']&&4.\\
    &3\arrow[ur,"d"']&
    \end{tikzcd}
    \]
    For each vertex $i$ of $Q_H$, let $P_i=e_iH$, where $e_i$ is the idempotent associated to $i$. We consider two $H$-modules $M$ and $S_2$ given by the following exact sequences
    \[
    0\rightarrow P_3\xrightarrow{f_c}P_1\xrightarrow{\pi}M\rightarrow0,\quad0\rightarrow P_4\xrightarrow{f_b}P_2\rightarrow S_2\rightarrow0,
    \]
    where $f_p$ denotes the morphism induced by an arrow $p$. Let
    \[\PP=M[1]\oplus P_1[1]\oplus P_4[1]\oplus S_2 \in \emod{2}{H}.\]
    It is straightforward to check that $\PP$ is a silting object in $\D^b(\mod H)$, and hence, by Lemma~\ref{lem:tilt-silt}, is a tilting object in $\emod{2}{H}$. Moreover, a direct calculation shows that $\Hom_{\D^b(\mod H)}(\PP,\PP[-1])=0$, which shows that $\PP$ is a tilting object in $\D^b(\mod H)$. A direct computation of its endomorphism algebra gives
    \[\REnd_{\mod H}(\PP)\qis\End_{\D^b(\mod H)}(\PP)\cong \Lambda.\]
    Therefore $\Lambda$ is $2$-tilted.
\end{example}

\begin{example}
Let $\mathbb{X}$ be a weighted projective line of tubular or wild type and let $T$ be its canonical tilting object; see \cite[Theorem~10.9]{Lenzing}. Then $\Lambda:=\End_{\Coh\mathbb{X}}(T)$ is quasi-$1$-tilted, and hence quasi-$d$-tilted for every $d\geq1$. Since $\mathbb{X}$ is tubular or wild, $\D^b(\Coh\mathbb{X})$ is not triangle equivalent to $\D^b(\mod A)$ for any finite-dimensional hereditary algebra $A$; cf. \cite[Section~10]{Lenzing}. Together with the triangle equivalence $\D^b(\mod\Lambda)\simeq\D^b(\Coh\mathbb{X})$, this shows that $\Lambda$ is not of hereditary algebra type. In particular, $\Lambda$ is not $d$-tilted for any $d\geq1$.
\end{example}

\begin{example}
    Let $d\geq 2$ and $H=\k Q_H$, where $Q_H$ is given by
    \[\xymatrix@R=.3cm{
    &&&3\\
    Q_H\colon&1\ar[r]&2\ar[ru]\ar[rd]\\
    &&&4
    }\]
    For each vertex $i$ of $Q_H$, let $P_i=e_iH$, where $e_i$ is the idempotent of $H$ associated to $i$. Let $T=T_1\oplus T_2\oplus T_3\oplus T_4\in\emod{d}{H}$, where $T_1=P_3$, $T_2=(P_4\to P_2)$ with $P_2$ in degree zero and the map induced by the arrow from $2$ to $4$, $T_3=P_4[d-1]$ and $T_4=P_1[d-1]$. It is straightforward to check that the dg endomorphism algebra $\huaEnd_H(T)$ is quasi-isomorphic to $B:=(\k Q_B/(\beta\alpha), d_B)$, where $Q_B$ is given by
    \[\xymatrix@C=2.5pc{
    Q_B\colon&4 \ar[r]^{\gamma} \ar@/_1.5pc/[rr]_{\delta}
    & 3 \ar[r]^{\beta}
    & 2 \ar[r]^{\alpha}
    & 1
    }\]
    with $|\alpha|=|\gamma|=0$, $|\beta|=-d+2$ and $|\delta|=-d+1$, and where $d_B(\alpha)=d_B(\beta)=d_B(\gamma)=0$ and $d_B(\delta)=\gamma\beta$. Since $H^{i}(B)=0$ for all $i>0$ and $\thick(T)$ contains all $P_i$'s, we have that $T$ is a silting object in $\D^b(\mod H)$, and hence a tilting object in $\emod{d}{H}$. Thus, $B$ is $d$-tilted.

    To compute the cohomology algebra $H^*(B)$, note that the image of $d_B$ is generated by $\gamma\beta$, and $\delta\alpha$ belongs to the kernel of $d_B$. Hence, $H^*(B)\cong C:=\k Q_C/(\gamma\beta,\beta\alpha)$, where $Q_C$ is given by
    \[\xymatrix@C=2.5pc{
    Q_C\colon &4 \ar[r]^{\gamma} \ar@/_1.5pc/[rrr]_{\theta}
    & 3 \ar[r]^{\beta}
    & 2 \ar[r]^{\alpha}
    & 1
    }\]
    with $|\alpha|=|\gamma|=0$, $|\beta|=-d+2$ and $|\theta|=-d+1$. Here, the arrow $\theta$ corresponds to the path $\delta\alpha$ in the quiver $Q_B$. For each vertex $i$ of $Q_C$, let $P'_i=e'_iC$, where $e'_i$ is the idempotent of $C$ associated to $i$, and let $S'_i$ be the simple module associated to the vertex $i$. 

    We first compute the global dimension of $\emod{d}{C}$. Note that we have the following triangles in $\Dfd(C)$:
    \[S'_1\rightarrow P'_2\rightarrow S'_2\rightarrow S'_1[1],\]
    \[S'_2[d-2]\rightarrow P'_3\rightarrow S'_3\rightarrow S'_2[d-1],\]
    \[S'_3\oplus S'_1[d-1]\rightarrow P'_4\rightarrow S'_4\rightarrow S'_3[1]\oplus S'_1[d].\]
    Since $P'_1=S'_1$, a direct calculation shows
    \[\pd_{\emod{1}{C}}S'_1=0,\ \pd_{\emod{1}{C}}S'_2=1,\ \pd_{\emod{1}{C}}S'_3=d,\ \pd_{\emod{1}{C}}S'_4=d+1.\]
    Therefore, we have $\gl(\emod{1}{C})=d+1$. Hence, by Lemma~\ref{lem:extend-gl}, we have
    \[\gl(\emod{d}{C})=2d.\]
    So, by Lemma~\ref{lem:Dfd-per}, $\per(C)=\Dfd(C)$.
    
    Let $X=P'_4/S'_3$. A direct calculation shows that $\Hom(X,X)\cong\k$ and $\nu X\cong X[2]$, where $\nu=-\Lotimes_C DC$ is the Nakayama functor with $D$ the standard duality of vector spaces. Hence, $X$ is indecomposable and $\Hom(X,X[2])\cong D\Hom(X,X)\cong\k$. Consequently, $\Dfd(C)$ is not triangle equivalent to the bounded derived category of an Ext-finite hereditary category. Thus, $C$ and $H^*(B)$ are not piecewise hereditary, and hence not $d$-tilted. In particular, $B$ is not quasi-isomorphic to $H^*(B)$.
    
    Moreover, the inclusion $S'_1[d-1]\hookrightarrow X$ and the projection $X\twoheadrightarrow S'_4$ show
    \[\Hom(X,S'_1[d+1])\cong D\Hom(S'_1[d-1],X)\neq 0,\]
    \[\Hom(S'_4[d-1],X[d+1])\cong D\Hom(X,S'_4)\neq 0.\]
    Since both $S'_1$ and $S'_4[d-1]$ belong to $\emod{d}{C}$, we have 
    \[\pd_{\emod{d}{C}}X\geq d+1\text{ and }\id_{\emod{d}{C}}X\geq d+1.\]
    It follows that $\emod{d}{C}$ and $\emod{d}{H^*(B)}$ do not admit a shod $s$-torsion pair.
\end{example}

\subsection*{Use of AI}
We used AI tools to survey the literature, to find references on specific questions about dg categories, and to improve the exposition and correct grammatical and typographical errors. Our mathematical discussions with these tools led, in particular, to the proof of Proposition~\ref{prop:compression}. We wrote the proofs ourselves and take full responsibility for the mathematical content of this paper.

\bibliographystyle{plain}
\bibliography{references}

\end{document}